\pdfoutput=1
\documentclass[onefignum,onetabnum]{siamonline220329}
\usepackage{_settings}

\title{The linear sampling method for random sources in elasticity\thanks{Submitted to the editors DATE.
\funding{This work was supported by the Agence de l'innovation de d\'efense (AID) through the Centre Interdisciplinaire d'\'Etudes pour la D\'efense et la S\'ecurit\'e (CIEDS), project NOLONDE (convention 2024 65 0042).}}}

\headers{LSM for random sources in elasticity}{E. Jung and H. Montanelli}

\ifpdf
\hypersetup{
  pdftitle={The linear sampling method for random sources in elasticity},
  pdfauthor={E. Jung and H. Montanelli}
}
\fi

\author{Esteban Jung\thanks{Inria, Unité de Mathématiques Appliquées, ENSTA, Institut Polytechnique de Paris, 91120 Palaiseau, France (\email{esteban.jung@ensta.fr}, \email{hadrien.montanelli@inria.fr}).}
\and Hadrien Montanelli\footnotemark[2]}

\begin{document}

\maketitle

\begin{abstract}
We present an extension of the linear sampling method for solving the inverse elastic scattering problem by a rigid obstacle from data generated by randomly distributed point forces. The forces are uncontrolled: their positions and polarizations are unknown, and only the displacement fields recorded at the receivers are available. We introduce a correlation tensor that can be computed from the recorded data alone, and prove a Helmholtz--Kirchhoff identity for cross-correlations with an explicit bias for an arbitrary distribution of source polarizations. The bias vanishes when compressional and shear waves are equipartitioned; systematic deviations from equipartition produce a bias of first order, while random polarization errors with zero mean produce a bias of second order only. We then justify the linear sampling method with the imaginary near-field operator, and demonstrate the robustness and accuracy of our approach with numerical experiments in two dimensions.
\end{abstract}



\section{Introduction}

Inverse scattering problems consist in recovering information about an unknown object from the waves it scatters. They are nonlinear and severely ill-posed, so that reconstructions require regularization and, for iterative procedures, a good initial guess and many forward solves. Qualitative methods, such as the linear sampling method (LSM), remove the nonlinearity, the need for an initial guess, and the forward solves: they reconstruct the shape of an obstacle by solving, for each sampling point, a linear equation built from the data, without a priori knowledge of the physical properties or the topology of the obstacle \cite{colton1996,colton1997,colton2003}. They do not, however, remove the ill-posedness: this linear equation is ill-posed and must be regularized, e.g., with Tikhonov regularization and Morozov's discrepancy principle \cite{colton1997}. We refer to \cite{colton2018} for a historical account of the LSM, to \cite{cakoni2014, cakoni2016, colton2019} for its mathematical foundations, and to \cite{audibert2014, audibert2017} for the generalized LSM, which provides an exact characterization of the obstacle in terms of the measurements. The LSM has been extended to elastic waves, for far-field and near-field measurements and for various boundary conditions \cite{arens2001, charalambopoulos2002, nintcheufata2004, pourahmadian2017}. In all these works, the forces are \textit{controlled}: their positions and polarizations are known, and the medium's response to each of them is recorded.

\begin{figure}[t]
\centering
\begin{tikzpicture}[scale=1.0]
\def\R{2.8}    
\def\s{0.5}    
\def\L{0.85}   
\draw[black!45, dashed] (0,0) circle (\R);
\node[anchor=south west, black!70] at (0.66*\R, 0.74*\R) {$S_R$};
\draw[black, thick, fill=black!10, xshift=1.0cm, yshift=-0.2cm] plot[smooth cycle] coordinates {(-0.7,-0.5) (-0.7,0.5) (0.6,0.35) (0.6,-0.35)};
\node at (1.0, -0.2) {$D$};
\draw[black, thick, fill=black!5] plot[smooth cycle] coordinates {(-0.9,1.45) (-1.9,0.5) (-1.7,-1.05) (-0.55,-0.8) (-0.45,0.7)};
\node at (-1.05, -0.75) {$B$};
\node[cross out, draw, thick, scale=0.4] at (-1.40, 0) {};
\node[anchor=west] at (-1.35, 0.03) {$\bs{x}$};
\foreach \a/\d in {20/8, 95/-10, 160/6, 230/-7, 300/12} {
  \node[draw, fill, circle, scale=\s] at (\a:\R) {};
  \draw[-{Stealth[length=2.5mm]}, very thick, red!75!black] (\a:\R) -- ($(\a:\R)+(\a+\d:\L)$);
}
\foreach \a/\d in {55/-9, 125/7, 195/-6, 265/10, 335/-8} {
  \node[draw, fill, circle, scale=\s] at (\a:\R) {};
  \draw[-{Stealth[length=2.5mm]}, very thick, blue!75!black] (\a:\R) -- ($(\a:\R)+(\a+90+\d:\L)$);
}
\node[anchor=west] at ($(160:\R)+(0.12,-0.02)$) {$\bs{z}$};
\node[anchor=west, red!75!black] at (3.5, 1.0) {$\bs{p}\approx\er$ (P waves)};
\node[anchor=west, blue!75!black] at (3.5, 0.4) {$\bs{p}\approx\et$ (S waves)};
\node[anchor=west] at (3.5, -0.3) {$\bullet$ random point forces};
\node[anchor=west] at (3.5, -0.9) {$\times$ receivers};
\end{tikzpicture}
\caption{Passive elastic imaging with random point forces. The forces are located at random points $\bs{z}$ on a circle $S_R$ that encloses the obstacle $D$ to be imaged. Their polarizations $\bs{p}$ are random perturbations of the radial direction $\er$, which generates compressional (P) waves toward $D$, or of the tangential direction $\et$, which generates shear (S) waves. The total field is recorded at receivers $\bs{x}$ in a volume $B$.}
\label{fig:setup}
\end{figure}
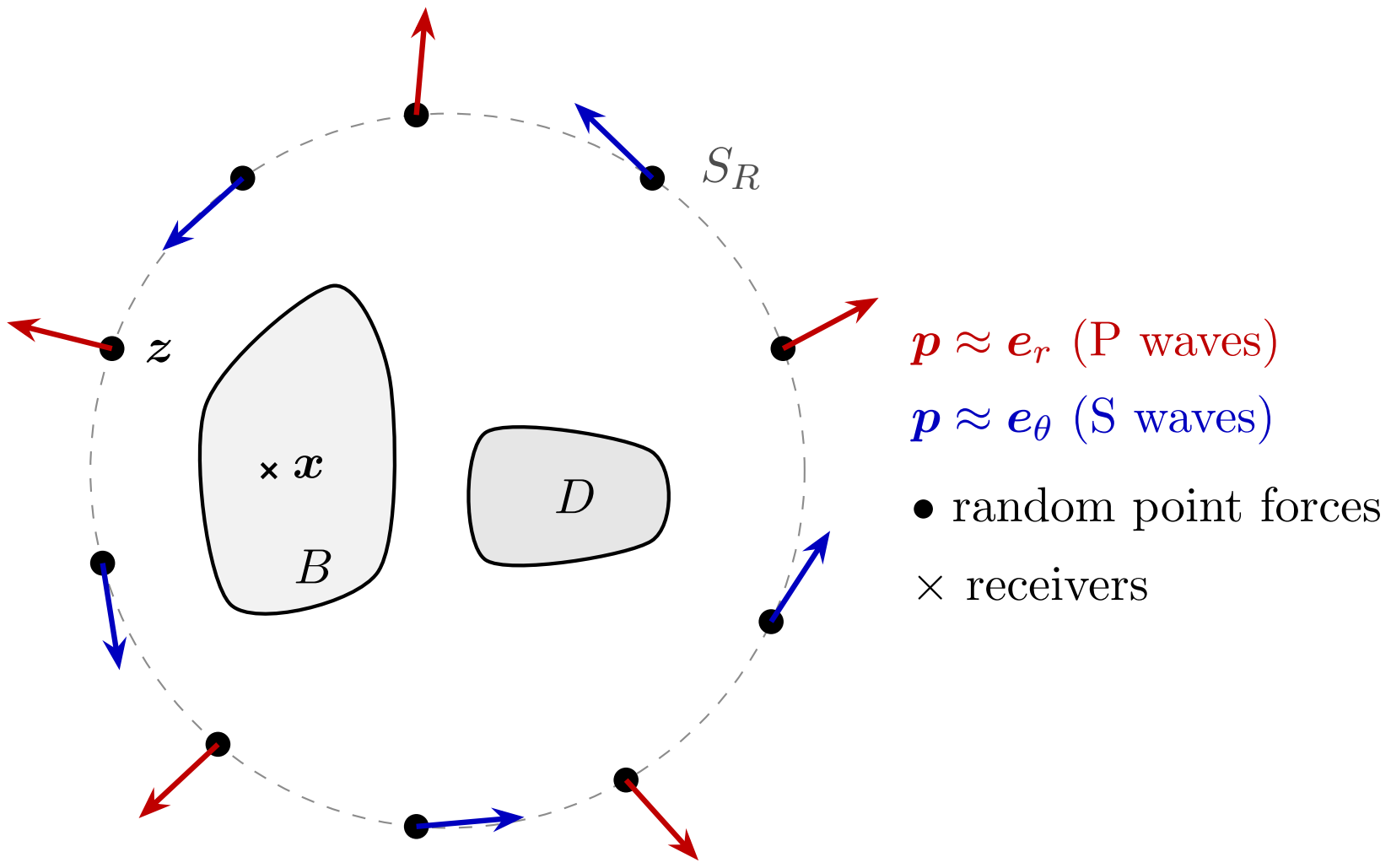

In seismology, the illumination often comes from \textit{uncontrolled}, random sources, such as microseisms and ocean swells, and only the receivers are controlled. In this setting of passive imaging, it is the cross-correlations between the signals recorded at pairs of receivers that convey information about the medium: under suitable assumptions on the sources, they reproduce the Green's function between the receivers, as if one of them were a source \cite{campillo2003, garnier2016, gouedard2008, shapiro2005, wapenaar2004, weaver2001}. For elastic waves, this phenomenon is closely tied to the notion of \textit{equipartition}: the cross-correlations of a diffuse elastic field reproduce the Green's tensor when compressional (P) and shear (S) waves carry energy in a specific ratio, which depends on the ratio of the two wave speeds \cite{hennino2001, sanchezsesma2006,weaver1982}. In this paper, we consider random point forces: their positions are random on a circle that encloses the obstacle, and their polarizations are random perturbations of the radial and tangential directions. Without perturbations, these sources would be equipartitioned; the perturbations break equipartition. We illustrate this setting in \cref{fig:setup}.

In previous papers \cite{montanelli2023, montanelli2024b}, we introduced extensions of the LSM to address the sound-soft inverse acoustic scattering problem with random sources and with data generated by small random scatterers. In that setting, waves are governed by the Helmholtz equation $\Delta u + k^2u = 0$, where $k>0$ is the wavenumber, and the incident field generated by a point source at $\bs{z}$ is the fundamental solution $\phi_k(\cdot,\bs{z})$, where $\phi_k(\bs{x},\bs{z}) = \frac{i}{4}H_0^{(1)}(k\vert\bs{x}-\bs{z}\vert)$. In the case of uncontrolled acoustic point sources at positions $\bs{z}_\ell$ on a surface $\Sigma$ that encloses the obstacle $D$ and the measurement points $\bs{x}_j$, the relevant matrix is the cross-correlation matrix
\begin{align}\label{eq:acoustic-C}
C_{jm} = \frac{2ik\vert\Sigma\vert}{L}\sum_{\ell=1}^L\overline{u(\bs{x}_j,\bs{z}_\ell)}u(\bs{x}_m,\bs{z}_\ell) - \left[\phi_k(\bs{x}_j,\bs{x}_m) - \overline{\phi_k(\bs{x}_j,\bs{x}_m)}\right],
\end{align}
where $u(\cdot,\bs{z}) = \phi_k(\cdot,\bs{z}) + u^s(\cdot,\bs{z})$ is the total field, $u^s(\cdot,\bs{z})$ is the scattered field. (The positions $\bs{z}_\ell$ need not be known to assemble $C$.) By the Helmholtz--Kirchhoff identity, $C$ approximates the imaginary near-field matrix $N-\overline{N}$, where $N_{jm}=u^s(\bs{x}_j,\bs{x}_m)$ is the near-field matrix for co-located sources and receivers, and the LSM can be applied to it \cite{montanelli2023}.

Passive imaging methods typically linearize the inverse problem: the correlations, or the Green's functions retrieved from them, are backpropagated by migration-type imaging functionals, whose analysis relies on the Born approximation, i.e., on weak scatterers \cite{draganov2006,garnier2016}. The LSM, by contrast, addresses the full nonlinear inverse problem for extended, strongly scattering obstacles, without linearization and without forward solves; to our knowledge, it has not yet been developed for passive elastic imaging. There are two main difficulties. First, elastic waves come in two types, P and S, which propagate at different speeds and are coupled by the obstacle through mode conversion. Second, the sources have a \textit{polarization}, i.e., a direction of force, and the polarization of random sources is not controlled. Helmholtz--Kirchhoff identities for the Kupradze tensor, the elastic analog of $\phi_k$, are well known \cite{ammari2013, ammari2015}, and correlation-type representations of the elastodynamic Green's tensor have been obtained in seismology and mathematical physics \cite{colindeverdiere2011, draganov2006, wapenaar2004, wapenaar2006}. In all of them, P and S waves enter with different weights, proportional to $1/k_p$ and $1/k_s$, where $k_p$ and $k_s$ are the P and S wavenumbers. Consequently, the cross-correlations of recorded fields reproduce the imaginary part of the near-field operator only if the sources illuminate the medium with P and S waves in that ratio. This raises two questions, which motivate this paper. First, what do the cross-correlations measure when the sources are only approximately equipartitioned, e.g., when their polarizations are random perturbations of the radial and tangential directions, and how far is it from $N-\overline{N}$? Second, can the LSM still be applied to these data?

The paper is organized as follows. We review the Navier equation, the Kupradze tensor, and the elastic scattering problem in \cref{sec:prelim}. We prove the Helmholtz--Kirchhoff identities for the Kupradze tensor, the total field, and the cross-correlations in \cref{sec:HK}, where we also answer the first question: the cross-correlations reproduce $N-\overline{N}$ up to an explicit bias, which is of first order for systematic deviations from equipartition and of second order for random polarization errors with zero mean. We answer the second question in \cref{sec:LSM}, where we justify the LSM with the imaginary near-field operator, and present experiments in \cref{sec:numerics}.

\section{Preliminaries}\label{sec:prelim}

\paragraph{Navier equation} The propagation of time-harmonic elastic waves in a homogeneous, isotropic medium with Lam\'e constants $\lambda$ and $\mu$, unit density, and angular frequency $\omega>0$ is governed by the Navier equation
\begin{align}\label{eq:navier}
\Delta^*\bs{u} + \omega^2\bs{u} = \bs{0}, \qquad \Delta^* := \mu\Delta + (\lambda+\mu)\nabla\dvg,
\end{align}
where $\bs{u}$ is the displacement field. We assume $\mu>0$ and $\lambda+2\mu>0$, which ensures strong ellipticity. The compressional (P) and shear (S) wavenumbers are
\begin{align}
k_p = \frac{\omega}{\sqrt{\lambda+2\mu}}, \qquad k_s = \frac{\omega}{\sqrt{\mu}},
\end{align}
with speeds $c_p=\omega/k_p$ and $c_s=\omega/k_s$. We write $\nabla^\perp = (-\partial_2,\partial_1)^T$ and $\dvg^\perp\bs{u} = \partial_1u_2-\partial_2u_1$, so that $\Delta = \nabla\dvg + \nabla^\perp\dvg^\perp$. Any solution to \cref{eq:navier} splits as $\bs{u}=\bs{u}_p+\bs{u}_s$, with
\begin{align}\label{eq:PS}
\bs{u}_p := -k_p^{-2}\nabla\dvg\bs{u}, \qquad \bs{u}_s := -k_s^{-2}\nabla^\perp\dvg^\perp\bs{u}, \qquad (\Delta+k_p^2)\bs{u}_p = (\Delta+k_s^2)\bs{u}_s = \bs{0}.
\end{align}
A solution $\bs{u}$ in the exterior of a bounded set is \textit{radiating} if $\bs{u}_p$ and $\bs{u}_s$ satisfy the Sommerfeld radiation condition with wavenumbers $k_p$ and $k_s$, respectively, i.e.,
\begin{align}\label{eq:kupradze-rc}
\lim_{r\to\infty}\sqrt{r}\left(\frac{\partial\bs{u}_\alpha}{\partial r} - ik_\alpha\bs{u}_\alpha\right) = \bs{0}, \quad r=\vert\bs{x}\vert, \quad \alpha\in\{p,s\}, \quad \text{(uniformly in $\bs{x}/\vert\bs{x}\vert$)};
\end{align}
it is \textit{incoming} if $\overline{\bs{u}}$ is radiating. The traction on a curve with unit normal $\bs{n}$ is
\begin{align}
T\bs{u} := 2\mu(\nabla^{\mrm{sym}}\bs{u})\bs{n} + \lambda(\dvg\bs{u})\bs{n}, \qquad \nabla^{\mrm{sym}}\bs{u} := \tfrac{1}{2}(\nabla\bs{u}+\nabla\bs{u}^T),
\end{align}
and $T$ acts column by column on matrix-valued fields. On $S_R=\{\bs{z}\in\R^2:\vert\bs{z}\vert=R\}$, the outward unit normal is $\bs{n}=\er=\bs{z}/\vert\bs{z}\vert$, and we write $\et=\er^\perp$ for the tangential unit vector.

\paragraph{Kupradze tensor} Recall that $\phi_k(\bs{x},\bs{y})=\frac{i}{4}H_0^{(1)}(k\vert\bs{x}-\bs{y}\vert)$, so that $(\Delta+k^2)\phi_k = -\delta_{\bs{y}}$. The Kupradze tensor \cite{ammari2015,kupradze1979} and its P and S parts are
\begin{align}\label{eq:kupradze}
& \Gamma(\bs{x},\bs{y}) := \frac{1}{\mu}\phi_{k_s}(\bs{x},\bs{y})I + \frac{1}{\omega^2}\nabla_{\bs{x}}\nabla_{\bs{x}}^T\left[\phi_{k_s}-\phi_{k_p}\right](\bs{x},\bs{y}), \\
& \Gamma_p := -\frac{1}{\omega^2}\nabla_{\bs{x}}\nabla_{\bs{x}}^T\phi_{k_p}, \qquad \Gamma_s := \Gamma-\Gamma_p = \frac{1}{\mu}\phi_{k_s}I + \frac{1}{\omega^2}\nabla_{\bs{x}}\nabla_{\bs{x}}^T\phi_{k_s}. \nonumber
\end{align}
With this sign convention, $\Delta^*_{\bs{x}}\Gamma(\cdot,\bs{y})+\omega^2\Gamma(\cdot,\bs{y}) = -\delta_{\bs{y}}I$, consistent with that of $\phi_k$. Since $\Gamma$, $\Gamma_p$, and $\Gamma_s$ are Hessians of radial functions of $\bs{x}-\bs{y}$ (up to multiples of $I$), they are symmetric matrices and symmetric in their arguments: $\Gamma_\alpha(\bs{x},\bs{y})^T=\Gamma_\alpha(\bs{x},\bs{y})=\Gamma_\alpha(\bs{y},\bs{x})$ for $\alpha\in\{p,s\}$. Each column of $\Gamma(\cdot,\bs{y})$ is radiating. For a polarization $\bs{p}\in S:=\{\bs{p}\in\R^2:\vert\bs{p}\vert=1\}$, we write $\Gamma(\cdot,\bs{y};\bs{p}):=\Gamma(\cdot,\bs{y})\bs{p}$.

\begin{remark}[Diagonal values]\label{rem:diag}
The imaginary part of $\Gamma$ is smooth, as it only involves Bessel functions of the first kind. Using $J_0(kr) = 1 - k^2r^2/4 + \OO(r^4)$, one finds
\begin{align}
\operatorname{Im}\Gamma(\bs{x},\bs{x}) = \frac{k_p^2+k_s^2}{8\omega^2}I, \qquad [\Gamma-\overline{\Gamma}](\bs{x},\bs{x}) = i\,\frac{k_p^2+k_s^2}{4\omega^2}I.
\end{align}
\end{remark}

The following far-field properties will be used repeatedly. They follow from the far-field expansions of the P and S parts of radiating solutions, each of which solves a Helmholtz equation \cite[sect.~1.3]{ammari2015}.

\begin{lemma}[Far-field behavior]\label{lem:far}
Let $\bs{u}$ be a radiating solution to \cref{eq:navier} outside some disk $B_{R}$, let $r=\vert\bs{z}\vert$, $\er=\bs{z}/r$, and $\et=\er^\perp$. Then, uniformly in $\er$,
\begin{enumerate}[label=(\alph*)]
\item $\vert\bs{u}(\bs{z})\vert = \OO(r^{-1/2})$;
\item P waves are asymptotically radial and S waves are asymptotically tangential:
\begin{align*}
\bs{u}_p = \er\er^T\bs{u}+\OO(r^{-3/2}), \qquad \bs{u}_s = \et\et^T\bs{u}+\OO(r^{-3/2});
\end{align*}
\item $T\bs{u} = \dfrac{i\omega^2}{k_p}\bs{u}_p + \dfrac{i\omega^2}{k_s}\bs{u}_s + \OO(r^{-3/2})$.
\end{enumerate}
These estimates are uniform for $\bs{u}=U(\cdot,\bs{x})\bs{p}$ with $\bs{x}$ in a compact set and $\bs{p}\in S$, where $U$ is the total field tensor defined below.
\end{lemma}

\begin{proof}
Each of $\bs{u}_p$ and $\bs{u}_s$ has a far-field expansion of the form $e^{ik_\alpha r}r^{-1/2}(\bs{a}_0+\bs{a}_1/r+\ldots)$. Since $\bs{u}_p$ is a gradient and $\bs{u}_s$ a rotated gradient, their leading terms are radial and tangential, respectively, which gives (a) and (b). For (c), the traction of the plane waves $\er e^{ik_pr}$ and $\et e^{ik_sr}$ equals $i(\lambda+2\mu)k_p = i\omega^2/k_p$ and $i\mu k_s = i\omega^2/k_s$ times the field, respectively.
\end{proof}

\paragraph{Forward scattering problem} Let $D\subset\R^2$ be a bounded open set with Lipschitz boundary such that $\R^2\setminus\overline{D}$ is connected; $D$ is the rigid obstacle to be imaged. For $\bs{y}\in\R^2\setminus\overline{D}$ and $\bs{p}\in\R^2$, a point force at $\bs{y}$ with polarization $\bs{p}$ generates the incident field $\Gamma(\cdot,\bs{y})\bs{p}$ and the scattered field $\bs{u}^{\mrm{sc}}(\cdot,\bs{y};\bs{p})\in H^1_{\mrm{loc}}(\R^2\setminus\overline{D})^2$, solution to the exterior Dirichlet problem
\begin{align}\label{eq:scattering}
\left\{
\begin{array}{ll}
\Delta^*\bs{u}^{\mrm{sc}}(\cdot,\bs{y};\bs{p}) + \omega^2\bs{u}^{\mrm{sc}}(\cdot,\bs{y};\bs{p}) = \bs{0} \quad \text{in $\R^2\setminus\overline{D}$}, \\[0.4em]
\bs{u}^{\mrm{sc}}(\cdot,\bs{y};\bs{p}) = -\Gamma(\cdot,\bs{y})\bs{p} \quad \text{on $\partial D$}, \\[0.4em]
\text{$\bs{u}^{\mrm{sc}}(\cdot,\bs{y};\bs{p})$ is radiating}.
\end{array}
\right.
\end{align}
This problem is well posed \cite{kupradze1979} and linear in $\bs{p}$. We define the scattered field tensor $\Usc(\bs{x},\bs{y})$ as the $2\times2$ matrix whose $j$th column is $\bs{u}^{\mrm{sc}}(\bs{x},\bs{y};\bs{e}_j)$, so that $\Usc(\bs{x},\bs{y})\bs{p}=\bs{u}^{\mrm{sc}}(\bs{x},\bs{y};\bs{p})$, and the total field tensor $U:=\Gamma+\Usc$. The total field at $\bs{x}$ due to a point force at $\bs{y}$ with polarization $\bs{p}$ is $\bs{u}(\bs{x},\bs{y};\bs{p}):=U(\bs{x},\bs{y})\bs{p}$, which vanishes on $\partial D$. 

We will also use the following uniqueness result for radiating solutions, which follows from the scalar case applied to the P and S parts.

\begin{lemma}[Rellich]\label{lem:rellich}
Let $\bs{u}$ be a solution to \cref{eq:navier} outside some disk $B_R$.
\begin{enumerate}[label=(\alph*)]
\item If $\bs{u}$ is both radiating and incoming, then $\bs{u}=\bs{0}$ outside $B_R$.
\item If $\bs{u}$ is radiating and extends to a solution to \cref{eq:navier} in $\R^2$, then $\bs{u}=\bs{0}$.
\end{enumerate}
\end{lemma}

\begin{proof}
Apply Rellich's lemma \cite[Lem.~2.12]{colton2019}, whose proof carries over to two dimensions, to $\bs{u}_p$ and $\bs{u}_s$, which are radiating solutions to Helmholtz equations by \cref{eq:PS}. In case (a), the radiation condition and its incoming counterpart imply that $\bs{u}_p$ and $\bs{u}_s$ decay faster than $r^{-1/2}$; in case (b), this follows from Green's formula in a large disk.
\end{proof}

The second Betti formula, the elastic analog of Green's second identity, applied to fields with point sources, is a key tool of this paper.

\begin{lemma}[Betti formula with sources]\label{lem:betti}
Let $\bs{x}\neq\bs{y}$ in $\R^2\setminus\overline{D}$, and let $V$ and $W$ be $2\times2$ tensor fields on $\R^2\setminus\overline{D}$ that satisfy, column by column and in the sense of distributions, $\Delta^*V+\omega^2V=-\delta_{\bs{x}}I$ and $\Delta^*W+\omega^2W=-\delta_{\bs{y}}I$ in $\R^2\setminus\overline{D}$. Assume that, for all $R,\epsilon>0$, $V\in H^1(B_R\setminus(\overline{D}\cup\overline{B_\epsilon(\bs{x})}))^{2\times2}$ and $W\in H^1(B_R\setminus(\overline{D}\cup\overline{B_\epsilon(\bs{y})}))^{2\times2}$, with $V=W=0$ on $\partial D$ in the sense of traces. Then, for every $R>0$ such that $B_R$ contains $\bs{x}$, $\bs{y}$, and $\overline{D}$,
\begin{align}\label{eq:betti}
\int_{S_R}\left[V(\bs{z})^T\,TW(\bs{z})-\big(TV(\bs{z})\big)^T\,W(\bs{z})\right]ds(\bs{z}) = W(\bs{x})-V(\bs{y})^T.
\end{align}
\end{lemma}

\begin{proof}
By interior regularity \cite[Thm.~6.4]{mclean2000}, $V$ and $W$ are smooth away from $\overline{D}\cup\{\bs{x},\bs{y}\}$, and $V-\Gamma(\cdot,\bs{x})$ and $W-\Gamma(\cdot,\bs{y})$ are smooth near $\bs{x}$ and $\bs{y}$. Apply the second Betti formula \cite[Thm.~4.4(iii)]{mclean2000} in $B_R\setminus\overline{D}$ minus small disks around $\bs{x}$ and $\bs{y}$: the term on $\partial D$ vanishes since $V=W=0$ there, and those of the small disks converge to $W(\bs{x})$ and $-V(\bs{y})^T$.
\end{proof}

By \cref{lem:betti}, exchanging source and receiver transposes the response. We will use this reciprocity to move the sources to the first argument of $U$.

\begin{proposition}[Reciprocity]\label{prop:recip}
For all $\bs{x}\neq\bs{y}$ in $\R^2\setminus\overline{D}$, $U(\bs{x},\bs{y})=U(\bs{y},\bs{x})^T$. Moreover, $\Usc(\bs{x},\bs{y})=\Usc(\bs{y},\bs{x})^T$ for all $\bs{x},\bs{y}\in\R^2\setminus\overline{D}$.
\end{proposition}

\begin{proof}
By \cref{eq:scattering}, $V=U(\cdot,\bs{x})$ and $W=U(\cdot,\bs{y})$ satisfy the assumptions of \cref{lem:betti}, so $U(\bs{x},\bs{y})-U(\bs{y},\bs{x})^T$ equals an integral over $S_R$ that does not depend on $R$. By \cref{lem:far}(b)--(c), the leading terms of its integrand cancel, so it is $\OO(R^{-1})$ and therefore vanishes. The second identity follows since $\Gamma$ is symmetric, and extends to $\bs{x}=\bs{y}$ by continuity.
\end{proof}

\paragraph{Inverse scattering problem} Let $\bs{x}_1,\ldots,\bs{x}_J$ be receivers in a bounded set $B\subset\R^2\setminus\overline{D}$, and let point forces with random polarizations $\bs{p}_1,\ldots,\bs{p}_L\in S$ be applied at random points $\bs{z}_1,\ldots,\bs{z}_L$ on a circle $S_R$ enclosing $B$ and $D$; see \cref{fig:setup}. The goal is to reconstruct $D$ from the total fields $\bs{u}(\bs{x}_j,\bs{z}_\ell;\bs{p}_\ell)$, given $\omega$, $\lambda$, and $\mu$. The $\bs{z}_\ell$ and $\bs{p}_\ell$ are unknown; only their statistics enter our analysis. In \cref{sec:HK}, we show that cross-correlations of these data approximate the imaginary part of the near-field operator, to which we apply the LSM in \cref{sec:LSM}.

\section{Helmholtz--Kirchhoff identities}\label{sec:HK}

\subsection{Kupradze tensor} The following identities, which connect the imaginary part of the Kupradze tensor to correlations, can be found in \cite[Prop.~1.15]{ammari2015}; see also \cite{ammari2013}.

\begin{theorem}[Helmholtz--Kirchhoff for $\Gamma$]\label{thm:HKG}
For $\bs{x}$ and $\bs{y}$ in a compact set and $R\to\infty$,
\begin{align}
& \Gamma_p(\bs{x},\bs{y})-\overline{\Gamma_p(\bs{x},\bs{y})} = \frac{2i\omega^2}{k_p}\int_{S_R}\overline{\Gamma_p(\bs{x},\bs{z})}\,\Gamma_p(\bs{z},\bs{y})\,ds(\bs{z})+\OO(R^{-1}), \label{eq:HKp}\\
& \Gamma_s(\bs{x},\bs{y})-\overline{\Gamma_s(\bs{x},\bs{y})} = \frac{2i\omega^2}{k_s}\int_{S_R}\overline{\Gamma_s(\bs{x},\bs{z})}\,\Gamma_s(\bs{z},\bs{y})\,ds(\bs{z})+\OO(R^{-1}), \label{eq:HKs}\\
& \int_{S_R}\overline{\Gamma_p(\bs{x},\bs{z})}\,\Gamma_s(\bs{z},\bs{y})\,ds(\bs{z}) = \OO(R^{-1}). \label{eq:HKps}
\end{align}
\end{theorem}

\begin{proof}
Start from the Helmholtz--Kirchhoff identity for $\phi_k-\overline{\phi_k}$, apply $-\omega^{-2}\nabla_{\bs{x}}\nabla_{\bs{x}}^T$, and use $\nabla_{\bs{z}}\nabla_{\bs{z}}^T\phi_k(\bs{z},\bs{y}) = -k^2\er\er^T\phi_k(\bs{z},\bs{y})+\OO(R^{-3/2})$ on $S_R$; this gives \cref{eq:HKp}, and \cref{eq:HKs} follows similarly. For \cref{eq:HKps}, note that $\overline{\Gamma_p}\Gamma_s$ is proportional to $\er\er^T\et\et^T=0$ at leading order.
\end{proof}

\subsection{Total field} We now extend these identities to the total field. For $\bs{x}\in\R^2\setminus\overline{D}$, \cref{prop:recip} gives $U(\bs{x},\bs{z})^T=U(\bs{z},\bs{x})$, so the columns of $\bs{z}\mapsto U(\bs{x},\bs{z})^T$ are radiating solutions to \cref{eq:navier} away from $\bs{x}$ and $\overline{D}$. We write $T_{\bs{z}}U(\bs{x},\bs{z})^T$ for their traction, and define $U_p(\bs{x},\bs{z})$ and $U_s(\bs{x},\bs{z})$ by requiring $U_p(\bs{x},\cdot)^T$ and $U_s(\bs{x},\cdot)^T$ to be the P and S parts of $U(\bs{x},\cdot)^T$, in the sense of \cref{eq:PS}.

\begin{theorem}[Helmholtz--Kirchhoff for $U$]\label{thm:HKU}
Let $K\subset\R^2\setminus\overline{D}$ be compact and $\bs{x},\bs{y}\in K$.
\begin{enumerate}[label=(\roman*)]
\item (Exact form.) For every $R>0$ such that $B_R$ contains $K$ and $\overline{D}$, and $\bs{x}\neq\bs{y}$,
\begin{align}\label{eq:HKU-exact}
U(\bs{x},\bs{y})-\overline{U(\bs{x},\bs{y})} = \int_{S_R}\left[\overline{U(\bs{x},\bs{z})}\,T_{\bs{z}}U(\bs{y},\bs{z})^T - \overline{T_{\bs{z}}U(\bs{x},\bs{z})^T}^T\,U(\bs{y},\bs{z})^T\right]ds(\bs{z}).
\end{align}
\item (Flux form.) Uniformly in $\bs{x},\bs{y}\in K$,
\begin{align}\label{eq:HKU-flux-PS}
U(\bs{x},\bs{y})-\overline{U(\bs{x},\bs{y})} = & \; \frac{2i\omega^2}{k_p}\int_{S_R}\overline{U_p(\bs{x},\bs{z})}\,U_p(\bs{y},\bs{z})^T\,ds(\bs{z}) \\
& \; + \frac{2i\omega^2}{k_s}\int_{S_R}\overline{U_s(\bs{x},\bs{z})}\,U_s(\bs{y},\bs{z})^T\,ds(\bs{z}) + \OO(R^{-1}), \nonumber
\end{align}
or, equivalently,
\begin{align}\label{eq:HKU-flux}
U(\bs{x},\bs{y})-\overline{U(\bs{x},\bs{y})} = & \; \frac{2i\omega^2}{k_p}\int_{S_R}\overline{U(\bs{x},\bs{z})}\,\er\er^T\,U(\bs{y},\bs{z})^T\,ds(\bs{z}) \\
& \; + \frac{2i\omega^2}{k_s}\int_{S_R}\overline{U(\bs{x},\bs{z})}\,\et\et^T\,U(\bs{y},\bs{z})^T\,ds(\bs{z}) + \OO(R^{-1}). \nonumber
\end{align}
\end{enumerate}
Both sides extend continuously to $\bs{x}=\bs{y}$.
\end{theorem}

\begin{proof}
For (i), by \cref{prop:recip}, $V(\bs{z}):=\overline{U(\bs{x},\bs{z})}^T=\overline{U(\bs{z},\bs{x})}$ and $W(\bs{z}):=U(\bs{y},\bs{z})^T=U(\bs{z},\bs{y})$ satisfy the assumptions of \cref{lem:betti}, since $\Delta^*$ has real coefficients. This gives
\begin{align*}
W(\bs{x})-V(\bs{y})^T = U(\bs{y},\bs{x})^T-\overline{U(\bs{x},\bs{y})} = U(\bs{x},\bs{y})-\overline{U(\bs{x},\bs{y})}.
\end{align*}
For (ii), \cref{lem:far}(b)--(c) give, for $\bs{w}\in\{\bs{x},\bs{y}\}$,
\begin{align*}
T_{\bs{z}}U(\bs{w},\bs{z})^T = i\omega^2\left(\frac{1}{k_p}\er\er^T+\frac{1}{k_s}\et\et^T\right)U(\bs{w},\bs{z})^T+\OO(R^{-3/2}).
\end{align*}
Inserting this into \cref{eq:HKU-exact}, the two terms of the integrand contribute equally, up to $\OO(R^{-2})$, and integrating over $S_R$, whose length is $2\pi R$, yields \cref{eq:HKU-flux}. Finally, \cref{lem:far}(b) gives $\er\er^TU(\bs{w},\bs{z})^T=U_p(\bs{w},\bs{z})^T+\OO(R^{-3/2})$ and $\et\et^T U(\bs{w},\bs{z})^T=U_s(\bs{w},\bs{z})^T+\OO(R^{-3/2})$, which, inserted into \cref{eq:HKU-flux}, yields \cref{eq:HKU-flux-PS}.
\end{proof}

The two flux forms state the same identity in two ways: \cref{eq:HKU-flux-PS} in terms of wave types, with the P and S parts weighted by their energy fluxes $1/k_p$ and $1/k_s$, as for $\Gamma$ in \cref{thm:HKG}; and \cref{eq:HKU-flux} in terms of force directions. They are equivalent because P waves are asymptotically radial and S waves tangential (\cref{lem:far}(b)): by reciprocity, a radial force at $\bs{z}$ excites the P part of the field and a tangential force its S part.

\begin{remark}
We make two remarks about \cref{thm:HKU}. First, for any $\bs{e}\in\R^2$,
\begin{align}\label{eq:forces}
\overline{U(\bs{x},\bs{z})}\,\bs{e}\bs{e}^T\,U(\bs{y},\bs{z})^T=\overline{\bs{u}(\bs{x},\bs{z};\bs{e})}\,\bs{u}(\bs{y},\bs{z};\bs{e})^T,
\end{align}
so the flux form \cref{eq:HKU-flux} correlates the fields generated by radial and by tangential point forces, weighted by $1/k_p$ and $1/k_s$. The positions of these forces need not be known: if $\bs{z}$ is uniformly distributed on $S_R$, each integral in \cref{eq:HKU-flux} is $\vert S_R\vert$ times an expectation over $\bs{z}$, which can be estimated by averaging the recorded correlations over the sources (\cref{sec:finite}). Their polarizations, however, must be prescribed: each force must point along $\er$ or $\et$, i.e., radially or tangentially with respect to its own position, and the two families must carry the weights $1/k_p$ and $1/k_s$, e.g., through their proportions (\cref{eq:two-family}). When the polarizations are random, this is no longer the case; this is the subject of the next subsection. Second, the numerical experiments in \cref{sec:numerics} suggest that the error in \cref{eq:HKU-flux} decays at the faster rate $\OO(R^{-2})$. 
\end{remark}

\subsection{Cross-correlation} Random point forces located at $\bs{z}\in S_R$ emit with random polarizations $\bs{p}\in S$. The receivers at $\bs{x}$ record the total field $\bs{u}(\bs{x},\bs{z};\bs{p})=U(\bs{x},\bs{z})\bs{p}$; neither $\bs{z}$ nor $\bs{p}$ is known. We assume that the positions $\bs{z}$ are uniformly distributed on $S_R$, and that the polarizations have the conditional second moment
\begin{align}\label{eq:Q}
\E\big[\bs{p}\bs{p}^T\,\vert\,\bs{z}\big] = Q(\bs{z}),
\end{align}
where $Q:S_R\to\R^{2\times2}$ is bounded, measurable, symmetric, and positive semidefinite.

\begin{definition}[Correlation tensor]\label{def:CQ}
For $\bs{x},\bs{y}\in\R^2\setminus\overline{D}$ inside $B_R$ and a bounded, measurable matrix field $Q:S_R\to\R^{2\times2}$, we define
\begin{align}\label{eq:CQ}
C_Q(\bs{x},\bs{y}) := \int_{S_R}\overline{U(\bs{x},\bs{z})}\,Q(\bs{z})\,U(\bs{y},\bs{z})^T\,ds(\bs{z}).
\end{align}
\end{definition}

Since $\bs{u}(\bs{y},\bs{z};\bs{p})^T=\bs{p}^TU(\bs{y},\bs{z})^T$, the expectation over $\bs{p}$ for a fixed $\bs{z}$ is
\begin{align}
\E\left[\overline{\bs{u}(\bs{x},\bs{z};\bs{p})}\,\bs{u}(\bs{y},\bs{z};\bs{p})^T\,\Big\vert\,\bs{z}\right] = \overline{U(\bs{x},\bs{z})}\,Q(\bs{z})\,U(\bs{y},\bs{z})^T,
\end{align}
and, since $\bs{z}$ has density $1/\vert S_R\vert$ on $S_R$, the integral in \cref{eq:CQ} is an expectation over $\bs{z}$. Hence
\begin{align}\label{eq:CQ-expect}
C_Q(\bs{x},\bs{y}) = \vert S_R\vert\,\E\left[\overline{\bs{u}(\bs{x},\bs{z};\bs{p})}\,\bs{u}(\bs{y},\bs{z};\bs{p})^T\right],
\end{align}
where the expectation is over both $\bs{z}$ and $\bs{p}$. Thus $C_Q$ is the expected cross-correlation of the fields \textit{recorded at the receivers}: it can be estimated without knowing $\bs{z}$ or $\bs{p}$ (\cref{sec:finite}). Moreover, $Q\mapsto C_Q$ is linear and, with
\begin{align}\label{eq:MK}
M_K := \sup_{R\geq R_K}\,\sup_{\bs{x},\bs{y}\in K}\,\vert S_R\vert\sup_{\bs{z}\in S_R}\Vert U(\bs{x},\bs{z})\Vert_2\,\Vert U(\bs{y},\bs{z})\Vert_2,
\end{align}
where $R_K$ is such that $B_{R_K}$ contains $K$ and $\overline{D}$ ($M_K$ is finite by \cref{lem:far}(a)), we have, for all $\bs{x},\bs{y}\in K$,
\begin{align}\label{eq:CQ-bound}
\Vert C_Q(\bs{x},\bs{y})\Vert_2 \leq M_K\Vert Q\Vert_\infty, \qquad \Vert Q\Vert_\infty := \sup_{\bs{z}\in S_R}\Vert Q(\bs{z})\Vert_2.
\end{align}

The flux form \cref{eq:HKU-flux} is itself a correlation tensor: with the \textit{equipartitioned} second moment
\begin{align}\label{eq:Qeq}
\Qeq := \frac{1}{k_p}\er\er^T + \frac{1}{k_s}\et\et^T,
\end{align}
it reads
\begin{align}\label{eq:HKU-Qeq}
U(\bs{x},\bs{y})-\overline{U(\bs{x},\bs{y})} = 2i\omega^2C_{\Qeq}(\bs{x},\bs{y}) + \OO(R^{-1}).
\end{align}
In other words, \cref{eq:HKU-flux} requires a specific weighting of the polarizations, which depends on their direction relative to $\bs{z}$, while the data provide the weighting $Q$ chosen by the sources. Comparing the two yields our main identity.

\begin{theorem}[Helmholtz--Kirchhoff for cross-correlations]\label{thm:HKC}
Let $K\subset\R^2\setminus\overline{D}$ be compact, let $\kappa>0$, and let $E:=Q-\kappa\Qeq$. Then, uniformly in $\bs{x},\bs{y}\in K$,
\begin{align}\label{eq:HKC}
[\Usc-\overline{\Usc}](\bs{x},\bs{y}) = -[\Gamma-\overline{\Gamma}](\bs{x},\bs{y}) + \frac{2i\omega^2}{\kappa}C_Q(\bs{x},\bs{y}) - \frac{2i\omega^2}{\kappa}C_E(\bs{x},\bs{y}) + \OO(R^{-1}).
\end{align}
\end{theorem}

\begin{proof}
Write $\Qeq=(Q-E)/\kappa$ in \cref{eq:HKU-Qeq}, use the linearity of $Q\mapsto C_Q$ and $U=\Gamma+\Usc$.
\end{proof}

The term $C_E$ is the \textit{bias}: it is the correlation tensor of the deviation of $Q$ from equipartition, and it vanishes when $Q=\kappa\Qeq$, in which case \cref{eq:HKC} reduces to \cref{eq:HKU-Qeq}. This is the case for the following \textit{two-family design}: each source is polarized along $\er$ with probability $\pi_p$ and along $\et$ with probability $\pi_s$, where
\begin{align}\label{eq:two-family}
\pi_p := \frac{\kappa}{k_p}, \qquad \pi_s := \frac{\kappa}{k_s}, \qquad \kappa := \left(\frac{1}{k_p}+\frac{1}{k_s}\right)^{-1} = \frac{k_pk_s}{k_p+k_s}.
\end{align}
Then $Q=\pi_p\er\er^T+\pi_s\et\et^T=\kappa\Qeq$, with polarizations of unit norm, and, by \cref{eq:forces}, $C_Q/\kappa$ is the right-hand side of \cref{eq:HKU-flux}. Since $k_p$ and $k_s$ are known, so is $\kappa$: the weights $1/k_p$ and $1/k_s$ are carried by the proportions of the two families; the family of each source need not be known.

\begin{remark}[Interpretation]\label{rem:interp}
Under $\Qeq$, the S/P intensity ratio of the incoming plane waves seen from $K$ is $(k_s/k_p)^2=(c_p/c_s)^2$. This is the two-dimensional equipartition ratio of diffuse elastic fields \cite{sanchezsesma2006, weaver1982}. Isotropic polarizations, $Q=\frac{1}{2}I$, are not equipartitioned: since $k_p\neq k_s$, $E=\frac{1}{2}I-\kappa\Qeq$ does not vanish for any $\kappa>0$, and the bias is of order one.
\end{remark}

\subsection{Robustness} We now quantify how the identity degrades when the sources are only approximately equipartitioned.

\begin{corollary}[First-order robustness]\label{cor:robust}
Let $\kappa>0$ and $E:=Q-\kappa\Qeq$. Then, uniformly in $\bs{x},\bs{y}\in K$,
\begin{align}\label{eq:bias-bound}
\left\Vert[\Usc-\overline{\Usc}](\bs{x},\bs{y}) + [\Gamma-\overline{\Gamma}](\bs{x},\bs{y}) - \frac{2i\omega^2}{\kappa}C_Q(\bs{x},\bs{y})\right\Vert_2 \leq \frac{2\omega^2M_K}{\kappa}\Vert E\Vert_\infty + \OO(R^{-1}).
\end{align}
\end{corollary}

\begin{proof}
Combine \cref{eq:HKC} and \cref{eq:CQ-bound}.
\end{proof}

We call this robustness \emph{first order} because the bias depends linearly on the deviation from equipartition: if $\Vert E\Vert_\infty=\OO(\epsilon)$, then the right-hand side of \cref{eq:bias-bound} is $\OO(\epsilon)$. 

Random errors do better, provided their mean is small. Consider the two-family design \cref{eq:two-family} with perturbed polarizations
\begin{align}\label{eq:perturbed}
\bs{p}^{(1)} = \er+\bs{\delta}^{(1)}, \qquad \bs{p}^{(2)} = \et+\bs{\delta}^{(2)},
\end{align}
which occur with probabilities $\pi_p$ and $\pi_s$, respectively, where $\bs{\delta}^{(1)}$ and $\bs{\delta}^{(2)}$ are random vectors, whose laws may depend on $\bs{z}$.

\begin{corollary}[Second-order robustness]\label{cor:second}
Assume that there exist $\epsilon>0$ and constants $c_1,c_2>0$, independent of $\epsilon$, such that, for all $\bs{z}$ and $j\in\{1,2\}$,
\begin{align}
\big\vert\E[\bs{\delta}^{(j)}]\big\vert \leq c_1\epsilon^2, \qquad \E\big[\vert\bs{\delta}^{(j)}\vert^2\big] \leq c_2\epsilon^2.
\end{align}
Then, with $\kappa$ as in \cref{eq:two-family}, $\Vert Q-\kappa\Qeq\Vert_\infty\leq(2c_1+c_2)\epsilon^2$, and the bias in \cref{cor:robust} is $\OO(\epsilon^2)$.
\end{corollary}

\begin{proof}
Expanding and taking expectations gives
\begin{align*}
\E\big[\bs{p}^{(1)}(\bs{p}^{(1)})^T\big]-\er\er^T = \E[\bs{\delta}^{(1)}]\,\er^T + \er\,\E[\bs{\delta}^{(1)}]^T + \E\big[\bs{\delta}^{(1)}(\bs{\delta}^{(1)})^T\big],
\end{align*}
so that, since $\Vert\bs{a}\bs{b}^T\Vert_2=\vert\bs{a}\vert\vert\bs{b}\vert$ and $\Vert\E[\bs{\delta}\bs{\delta}^T]\Vert_2\leq\E[\vert\bs{\delta}\vert^2]$,
\begin{align*}
\Big\Vert\E\big[\bs{p}^{(1)}(\bs{p}^{(1)})^T\big]-\er\er^T\Big\Vert_2 \leq 2\,\big\vert\E[\bs{\delta}^{(1)}]\big\vert + \E\big[\vert\bs{\delta}^{(1)}\vert^2\big] \leq (2c_1+c_2)\epsilon^2,
\end{align*}
and similarly for $\bs{p}^{(2)}$ and $\et$. The result follows since $Q-\kappa\Qeq$ is the sum of these two differences, weighted by $\pi_p$ and $\pi_s$, with $\pi_p+\pi_s=1$, and by \cref{cor:robust}.
\end{proof}

The key assumption is on the mean of the perturbations: perturbations of size $\epsilon$ are allowed if their mean is $\OO(\epsilon^2)$. A systematic rotation by $\alpha_0\neq0$, by contrast, gives $\vert\E[\bs{\delta}^{(j)}]\vert\approx\vert\alpha_0\vert$ and a first-order bias.

Random rotations are the main example. Let $\alpha$ and $\gamma$ have the same symmetric law with variance $\sigma^2$, independent of $\bs{z}$, and consider the two-family design \cref{eq:two-family} with polarizations
\begin{align}\label{eq:rotations}
\bs{p}^{(1)} = \cos\alpha\,\er+\sin\alpha\,\et = \er+\bs{\delta}^{(1)}, \qquad \bs{p}^{(2)} = -\sin\gamma\,\er+\cos\gamma\,\et = \et+\bs{\delta}^{(2)}.
\end{align}
These are of the form \cref{eq:perturbed}, with
\begin{align*}
\bs{\delta}^{(1)} = (\cos\alpha-1)\er+\sin\alpha\,\et, \qquad \bs{\delta}^{(2)} = -\sin\gamma\,\er+(\cos\gamma-1)\et.
\end{align*}
Since the law of $\alpha$ is symmetric, $\E[\sin\alpha]=0$, so that
\begin{align*}
\big\vert\E[\bs{\delta}^{(1)}]\big\vert = 1-\E[\cos\alpha] \leq \frac{\sigma^2}{2}, \qquad \E\big[\vert\bs{\delta}^{(1)}\vert^2\big] = 2\big(1-\E[\cos\alpha]\big) \leq \sigma^2,
\end{align*}
since $1-\cos\alpha\leq\alpha^2/2$; the same holds for $\bs{\delta}^{(2)}$. Hence \cref{cor:second} applies with $\epsilon=\sigma$, $c_1=1/2$, and $c_2=1$. In this case, the bias can also be computed exactly, which gives the sharper constant $\vert c_p-c_s\vert$ instead of $2(c_p+c_s)$.

\begin{corollary}[Polarization noise]\label{cor:noise}
Consider the random rotations as in \cref{eq:rotations}, and let $b:=\E[\sin^2\alpha]$ and $\Theta:=\et\et^T-\er\er^T$. Then, uniformly in $\bs{x},\bs{y}\in K$,
\begin{align}\label{eq:noise-bias}
[\Usc-\overline{\Usc}](\bs{x},\bs{y}) + [\Gamma-\overline{\Gamma}](\bs{x},\bs{y}) = \frac{2i\omega^2}{\kappa} C_Q(\bs{x},\bs{y}) - 2i\omega^2 b\left(\frac{1}{k_p}-\frac{1}{k_s}\right)C_\Theta(\bs{x},\bs{y}) + \OO(R^{-1}).
\end{align}
The bias is bounded by $2\omega\vert c_p-c_s\vert M_K\,b$, with $b\leq\sigma^2$. If $\alpha,\gamma\sim\mathcal{N}(0,\sigma^2)$, then $b=\frac{1}{2}(1-e^{-2\sigma^2})$.
\end{corollary}

\begin{proof}
By symmetry, $\E[\sin\alpha\cos\alpha]=0$, so $E=Q-\kappa\Qeq=b(\pi_p-\pi_s)\Theta=\kappa b\left(\frac{1}{k_p}-\frac{1}{k_s}\right)\Theta$. Apply \cref{thm:HKC}, and \cref{eq:CQ-bound} with $\Vert\Theta\Vert_2=1$ and $\omega^2\vert1/k_p-1/k_s\vert=\omega\vert c_p-c_s\vert$. Finally, $b\leq\E[\alpha^2]=\sigma^2$, and $\E[\cos2\alpha]=e^{-2\sigma^2}$ for Gaussian $\alpha$.
\end{proof}

Although the polarizations are random, \cref{cor:noise} is deterministic: it only involves their second moment $Q$, through $C_Q$, which is the mean of the correlations over the sources by \cref{eq:CQ-expect}. The randomness of a single realization, i.e., the fluctuations of the correlations of finitely many sources around their mean, is quantified in \cref{sec:finite}.

\subsection{Finitely many sources}\label{sec:finite} In practice, we only have access to finitely many sources. Let $(\bs{z}_\ell,\bs{p}_\ell)$, $1\leq\ell\leq L$, be independent copies of $(\bs{z},\bs{p})$, with $\bs{z}$ uniformly distributed on $S_R$, $\bs{p}\in S$, and $\E\big[\bs{p}\bs{p}^T\,\vert\,\bs{z}\big]=Q(\bs{z})$. Motivated by \cref{eq:CQ-expect}, we define the empirical correlation, which estimates $C_Q$ from the $L$ recorded fields,
\begin{align}\label{eq:CL}
\widehat{C}_Q(\bs{x},\bs{y}) := \frac{\vert S_R\vert}{L}\sum_{\ell=1}^L\overline{\bs{u}(\bs{x},\bs{z}_\ell;\bs{p}_\ell)}\,\bs{u}(\bs{y},\bs{z}_\ell;\bs{p}_\ell)^T.
\end{align}

\begin{proposition}[From sums to integrals]\label{prop:sampling}
Let $\tau\in(0,1)$ and $\bs{x},\bs{y}\in K$. Then, with probability at least $1-\tau$,
\begin{align}
\Vert \widehat{C}_Q(\bs{x},\bs{y})-C_Q(\bs{x},\bs{y})\Vert_2 \leq \frac{M_K}{\sqrt{\tau L}}.
\end{align}
\end{proposition}

\begin{proof}
The terms $X_\ell:=\vert S_R\vert\,\overline{U(\bs{x},\bs{z}_\ell)}\bs{p}_\ell\bs{p}_\ell^TU(\bs{y},\bs{z}_\ell)^T$ are independent and identically distributed, with $\E[X_\ell]=C_Q(\bs{x},\bs{y})$ by \cref{eq:CQ-expect}, and $\Vert X_\ell\Vert_F\leq M_K$ since $X_\ell$ has rank one and $\vert\bs{p}_\ell\vert=1$. Hence $\E\big[\Vert \widehat{C}_Q-C_Q\Vert_F^2\big]\leq M_K^2/L$, and we conclude with Chebyshev's inequality.
\end{proof}

\begin{remark}[Equispaced and perturbed sources]\label{rem:quadrature}
The rate $1/\sqrt{L}$ of \cref{prop:sampling} is slow. If the positions are equispaced within each family, $\widehat{C}_Q$ is the trapezoidal rule approximation of $C_Q$, which converges exponentially since the integrand is analytic and periodic, independently of $R$ once $L\gtrsim2k_s\rho$, where $B_\rho$ contains $K$ and $\overline{D}$ \cite{trefethen2014}. For perturbed positions $\bs{z}_\ell=R(\cos\theta_\ell,\sin\theta_\ell)$, with $\theta_\ell=2\pi(\ell-1+\beta_\ell)/L$ and $\beta_\ell\in[0,\beta]$, as in \cite{montanelli2023}, the convergence is only algebraic, and it has only been proven for $\beta<1$, since these points are perturbations of at most $\beta\pi/L$ of a shifted equispaced grid \cite{austin2017b}.
\end{remark}

\paragraph{Cross-correlation matrix} Let $\bs{x}_1,\ldots,\bs{x}_J$ be measurement points in some bounded volume $B\subset\R^2\setminus\overline{D}$, at which both components of the displacement are recorded. Motivated by \cref{thm:HKC}, we define the $2J\times2J$ cross-correlation matrix with $2\times2$ blocks
\begin{align}\label{eq:C-matrix}
C_{jm} := \frac{2i\omega^2}{\kappa}\widehat{C}_Q(\bs{x}_j,\bs{x}_m) - [\Gamma-\overline{\Gamma}](\bs{x}_j,\bs{x}_m), \qquad 1\leq j,m\leq J.
\end{align}
The diagonal blocks are given by \cref{rem:diag}, so no separate formula is needed for $j=m$. By \cref{cor:robust,cor:second,prop:sampling}, for approximately equipartitioned sources,
\begin{align}\label{eq:C-approx}
C_{jm} \approx N_{jm}-\overline{N_{jm}}, \qquad N_{jm} := \Usc(\bs{x}_j,\bs{x}_m), \qquad 1\leq j,m\leq J,
\end{align}
where $N$ is the elastic near-field matrix for co-located sources and receivers. This motivates the imaginary near-field operator studied in \cref{sec:LSM}.

\section{The linear sampling method}\label{sec:LSM}

We follow the framework of \cite{montanelli2023}, which we adapt to the Navier equation. Throughout this section, we make the following assumptions.

\begin{assumption}[Geometry]\label{ass:geo}
$D$ is a bounded Lipschitz domain such that $\R^2\setminus\overline{D}$ is connected. $B$ is a bounded Lipschitz domain such that $\overline{B}\cap\overline{D}=\emptyset$ and $\R^2\setminus\overline{B}$ is connected.
\end{assumption}

\begin{assumption}[Interior problem]\label{ass:int}
$\omega^2$ is not a Dirichlet eigenvalue of $-\Delta^*$ in $D$.
\end{assumption}

We consider the closed subspace of $L^2(B)^2$
\begin{align}
W(B) := \left\{\bs{g}\in L^2(B)^2 : \Delta^*\bs{g}+\omega^2\bs{g}=\bs{0} \text{ in $B$ in the sense of distributions}\right\},
\end{align}
equipped with the inner product $(\bs{v},\bs{w})_B:=\int_B\bs{v}\cdot\overline{\bs{w}}\,d\bs{x}$. Since $\Delta^*$ has real coefficients, $\bs{g}\in W(B)$ if and only if $\overline{\bs{g}}\in W(B)$.

\subsection{Operators and factorization} For $\bs{g}\in W(B)$, we define the volume potential and the corresponding scattered field,
\begin{align}
& \bs{v}^i[\bs{g}](\bs{x}) := \int_B\Gamma(\bs{x},\bs{y})\bs{g}(\bs{y})\,d\bs{y}, && \bs{x}\in\R^2, \\
& \bs{v}^{\mrm{sc}}[\bs{g}](\bs{x}) := \int_B\Usc(\bs{x},\bs{y})\bs{g}(\bs{y})\,d\bs{y}, && \bs{x}\in\R^2\setminus\overline{D}. \nonumber
\end{align}
The volume potential $\bs{v}^i[\bs{g}]$ belongs to $H^2_{\mrm{loc}}(\R^2)^2$ and satisfies $\Delta^*\bs{v}^i[\bs{g}]+\omega^2\bs{v}^i[\bs{g}]=-\bs{g}\chi_B$ in $\R^2$, where $\chi_B$ is the characteristic function of $B$. The scattered field $\bs{v}^{\mrm{sc}}[\bs{g}]$ is the radiating solution to \cref{eq:navier} in $\R^2\setminus\overline{D}$ with $\bs{v}^{\mrm{sc}}[\bs{g}]=-\bs{v}^i[\bs{g}]$ on $\partial D$. 

We introduce the near-field operator, the volume operator, and the boundary-to-near-field operator,
\begin{align}
& N:W(B)\to W(B), && N\bs{g} := \bs{v}^{\mrm{sc}}[\bs{g}]\vert_B, \\
& V:W(B)\to\Hh, && V\bs{g} := \bs{v}^i[\bs{g}]\vert_{\partial D}, \nonumber \\
& A:\Hh\to W(B), && A\bs{f} := \bs{w}\vert_B, \nonumber
\end{align}
where $\bs{w}\in H^1_{\mrm{loc}}(\R^2\setminus\overline{D})^2$ is the radiating solution to \cref{eq:navier} with $\bs{w}=\bs{f}$ on $\partial D$. These operators are well defined and bounded: $N\bs{g}$ solves the Navier equation in a neighborhood of $\overline{B}$, and $A$ is bounded since the exterior Dirichlet problem is well posed. We also use the conjugate operators $\overline{N}\bs{g}:=\overline{N\overline{\bs{g}}}$, $\overline{V}\bs{g}:=\overline{V\overline{\bs{g}}}$, and $\overline{A}\bs{f}:=\overline{A\overline{\bs{f}}}$; the latter maps $\bs{f}$ to the restriction to $B$ of the \textit{incoming} solution with boundary values $\bs{f}$. Since $\bs{v}^{\mrm{sc}}[\bs{g}]$ is the radiating solution with boundary values $-V\bs{g}$, we have the factorizations
\begin{align}\label{eq:factorization}
N = -AV, \qquad \overline{N} = -\overline{A}\,\overline{V}.
\end{align}

\begin{lemma}[Volume operator]\label{lem:V}
$V$ and $\overline{V}$ are injective with dense range.
\end{lemma}

\begin{proof}
Let $\bs{g}\in W(B)$ with $V\bs{g}=\bs{0}$. Then $\bs{v}^i[\bs{g}]$ solves \cref{eq:navier} in $D$ with zero boundary values, so it vanishes in $D$ by \cref{ass:int}. By unique continuation in the connected set $\R^2\setminus\overline{B}$, which contains $D$, it vanishes in $\R^2\setminus\overline{B}$. Since $\bs{v}^i[\bs{g}]\in H^2_{\mrm{loc}}(\R^2)^2$, its restriction to $B$ belongs to $H^2_0(B)^2$. By density of $C_c^\infty(B)^2$ in $H^2_0(B)^2$, and since $\overline{\bs{g}}$ solves the Navier equation in the sense of distributions,
\begin{align}
-\Vert\bs{g}\Vert^2_{L^2(B)^2} = \int_B\left(\Delta^*\bs{v}^i[\bs{g}]+\omega^2\bs{v}^i[\bs{g}]\right)\cdot\overline{\bs{g}}\,d\bs{x} = 0,
\end{align}
and $\bs{g}=\bs{0}$. For the dense range, the adjoint $V^*:\Hm\to W(B)$ reads
\begin{align}
(V^*\bs{\psi})(\bs{y}) = \int_{\partial D}\overline{\Gamma(\bs{y},\bs{x}')}\,\bs{\psi}(\bs{x}')\,ds(\bs{x}'), \qquad \bs{y}\in B,
\end{align}
i.e., $V^*\bs{\psi}$ is the restriction to $B$ of $\overline{\mathcal{S}}\bs{\psi}:=\overline{\mathcal{S}\overline{\bs{\psi}}}$, where $\mathcal{S}:\Hm\to H^1_{\mrm{loc}}(\R^2)^2$ is the single-layer potential defined by
\begin{align}
(\mathcal{S}\bs{\psi})(\bs{x}) := \int_{\partial D}\Gamma(\bs{x},\bs{x}')\bs{\psi}(\bs{x}')\,ds(\bs{x}'), \qquad \bs{x}\in\R^2\setminus\partial D.
\end{align}
It is radiating, solves the Navier equation in $\R^2\setminus\partial D$, and its trace is continuous across $\partial D$ while its traction jumps by $\bs{\psi}$ \cite[Thm.~6.11]{mclean2000}; $\overline{\mathcal{S}}\bs{\psi}$ has the same properties, except that it is incoming. If $V^*\bs{\psi}=\bs{0}$, then $\overline{\mathcal{S}}\bs{\psi}=\bs{0}$ in $\R^2\setminus\overline{D}$ by unique continuation, so its trace on $\partial D$ vanishes. By \cref{ass:int}, $\overline{\mathcal{S}}\bs{\psi}=\bs{0}$ in $D$, and the jump of the traction across $\partial D$ gives $\bs{\psi}=\bs{0}$. The proof for $\overline{V}$ is identical.
\end{proof}

\begin{theorem}[Near-field operator]\label{thm:N}
$N$ and $\overline{N}$ are injective with dense range.
\end{theorem}

\begin{proof}
If $N\bs{g}=\bs{0}$, then $\bs{v}^{\mrm{sc}}[\bs{g}]=\bs{0}$ in $\R^2\setminus\overline{D}$ by unique continuation, so $V\bs{g}=-\bs{v}^{\mrm{sc}}[\bs{g}]\vert_{\partial D}=\bs{0}$, and $\bs{g}=\bs{0}$ by \cref{lem:V}. By \cref{prop:recip}, $N^*=\overline{N}$, which is injective for the same reasons; hence $N$ has dense range. The proof for $\overline{N}$ is identical.
\end{proof}

\begin{lemma}[Boundary-to-near-field operator]\label{lem:A}
$A$ and $\overline{A}$ are injective with dense range.
\end{lemma}

\begin{proof}
If $A\bs{f}=\bs{0}$, the radiating solution with boundary values $\bs{f}$ vanishes in $B$, hence in $\R^2\setminus\overline{D}$ by unique continuation, and $\bs{f}=\bs{0}$. The dense range follows from that of $N=-AV$ (\cref{thm:N}). The proof for $\overline{A}$ is identical.
\end{proof}

For $\bs{\zeta}\in\R^2$ and $\bs{p}\in S$, we write $\Gamma_{\bs{\zeta}}:=\Gamma(\cdot,\bs{\zeta};\bs{p})\vert_B$.

\begin{lemma}[Range of $A$]\label{lem:rangeA}
For $\bs{\zeta}\in\R^2$ and $\bs{p}\in S$, $\Gamma_{\bs{\zeta}}\in\mrm{Range}(A)$ if and only if $\bs{\zeta}\in D$.
\end{lemma}

\begin{proof}
If $\bs{\zeta}\in D$, then $\Gamma(\cdot,\bs{\zeta};\bs{p})\vert_{\partial D}\in\Hh$ and $\Gamma_{\bs{\zeta}}=A\,\Gamma(\cdot,\bs{\zeta};\bs{p})\vert_{\partial D}$. If $\bs{\zeta}\notin D$, assume that there exists $\bs{f}\in\Hh$ such that $A\bs{f}=\Gamma_{\bs{\zeta}}$. Then, by unique continuation in $(\R^2\setminus\overline{D})\setminus\{\bs{\zeta}\}$, the solution $\bs{w}\in H^1_{\mrm{loc}}(\R^2\setminus\overline{D})^2$ to the exterior Dirichlet problem with $\bs{w}\vert_{\partial D}=\bs{f}$ must coincide with $\Gamma(\cdot,\bs{\zeta};\bs{p})$ in $(\R^2\setminus\overline{D})\setminus\{\bs{\zeta}\}$. If $\bs{\zeta}\in\R^2\setminus\overline{D}$, this contradicts the regularity of $\bs{w}$. If $\bs{\zeta}\in\partial D$, the boundary condition gives $\Gamma(\cdot,\bs{\zeta};\bs{p})\vert_{\partial D}=\bs{f}\in\Hh$, which contradicts $\Gamma(\cdot,\bs{\zeta};\bs{p})\notin H^1(D)^2$ when $\bs{\zeta}\in\partial D$.
\end{proof}

\subsection{The imaginary near-field operator} Motivated by \cref{eq:C-approx}, we define the imaginary near-field operator
\begin{align}
I := N-\overline{N} : W(B)\to W(B), \qquad (I\bs{g})(\bs{x}) = \int_B\left[\Usc-\overline{\Usc}\right](\bs{x},\bs{y})\,\bs{g}(\bs{y})\,d\bs{y}, \quad \bs{x}\in B.
\end{align}

\begin{theorem}[Imaginary near-field operator]\label{thm:I}
$I$ is injective with dense range, and $I^*=-I$.
\end{theorem}

\begin{proof}
Assume $I\bs{g}=\bs{0}$. Then the radiating field $\bs{v}^{\mrm{sc}}[\bs{g}]$ and the incoming field $\overline{\bs{v}^{\mrm{sc}}[\overline{\bs{g}}]}$ coincide in $B$, hence in $\R^2\setminus\overline{D}$ by unique continuation. Their P and S parts are both radiating and incoming, so they vanish by \cref{lem:rellich}(a). Thus $\bs{v}^{\mrm{sc}}[\bs{g}]=\bs{0}$ in $\R^2\setminus\overline{D}$, and $\bs{g}=\bs{0}$ as in the proof of \cref{thm:N}. Since $N^*=\overline{N}$, we have $I^*=\overline{N}-N=-I$, so $I$ also has dense range.
\end{proof}

\begin{lemma}[Product volume operator]\label{lem:VV}
$\mathcal{V}:W(B)\to\Hh\times\Hh$ defined by $\mathcal{V}\bs{g}:=(V\bs{g},\overline{V}\bs{g})$ has dense range.
\end{lemma}

\begin{proof}
The adjoint reads $\mathcal{V}^*(\bs{\varphi},\bs{\psi})=V^*\bs{\varphi}+\overline{V}^*\bs{\psi}$, the sum of the restrictions to $B$ of the incoming conjugate single-layer potential $\overline{\mathcal{S}}\bs{\varphi}$ and of the radiating single-layer potential $\mathcal{S}\bs{\psi}$. If it vanishes, then $\overline{\mathcal{S}}\bs{\varphi}=-\mathcal{S}\bs{\psi}$ in $\R^2\setminus\overline{D}$ by unique continuation. This field is both radiating and incoming, hence zero. Both potentials then have zero trace on $\partial D$, vanish in $D$ by \cref{ass:int}, and the traction jumps give $\bs{\varphi}=\bs{\psi}=\bs{0}$.
\end{proof}

\begin{theorem}[LSM for $I$]\label{thm:lsm-I}
Let $\bs{p}\in S$.
\begin{enumerate}[label=(\roman*)]
\item If $\bs{\zeta}\in D$, then for every $\epsilon>0$ there exists $\bs{g}^\epsilon_{\bs{\zeta}}\in W(B)$ such that
\begin{align}\label{eq:lsm-approx}
\Vert I\bs{g}^\epsilon_{\bs{\zeta}}-\Gamma_{\bs{\zeta}}\Vert_{L^2(B)^2}<\epsilon,
\end{align}
and $V\bs{g}^\epsilon_{\bs{\zeta}}$ and $\overline{V}\bs{g}^\epsilon_{\bs{\zeta}}$ remain bounded in $\Hh$ as $\epsilon\to0$.
\item If $\bs{\zeta}\notin D$, then every $\bs{g}^\epsilon_{\bs{\zeta}}\in W(B)$ that satisfies \cref{eq:lsm-approx} for all $\epsilon>0$ is such that
\begin{align}
\lim_{\epsilon\to0}\left(\Vert V\bs{g}^\epsilon_{\bs{\zeta}}\Vert_{\Hh} + \Vert\overline{V}\bs{g}^\epsilon_{\bs{\zeta}}\Vert_{\Hh}\right) = \infty.
\end{align}
\end{enumerate}
\end{theorem}

\begin{proof}
For (i), let $\bs{\zeta}\in D$, so that $\Gamma_{\bs{\zeta}}=A\bs{f}_{\bs{\zeta}}$ with $\bs{f}_{\bs{\zeta}}:=\Gamma(\cdot,\bs{\zeta};\bs{p})\vert_{\partial D}$ by \cref{lem:rangeA}. By \cref{lem:VV}, there exists $\bs{g}\in W(B)$ with $\Vert V\bs{g}+\bs{f}_{\bs{\zeta}}\Vert\leq\delta$ and $\Vert\overline{V}\bs{g}\Vert\leq\delta$. By \cref{eq:factorization},
\begin{align}
\Vert I\bs{g}-\Gamma_{\bs{\zeta}}\Vert = \Vert -A(V\bs{g}+\bs{f}_{\bs{\zeta}}) + \overline{A}\,\overline{V}\bs{g}\Vert \leq \left(\Vert A\Vert+\Vert\overline{A}\Vert\right)\delta,
\end{align}
and we choose $\delta=\epsilon/(\Vert A\Vert+\Vert\overline{A}\Vert)$. For (ii), let $\bs{\zeta}\notin D$, and assume that $V\bs{g}^{\epsilon_n}_{\bs{\zeta}}$ and $\overline{V}\bs{g}^{\epsilon_n}_{\bs{\zeta}}$ are bounded along a sequence $\epsilon_n\to0$. Extracting a subsequence, they converge weakly to some $\bs{f}$ and $\bs{h}$ in $\Hh$. Since $A$ and $\overline{A}$ are bounded, $I\bs{g}^{\epsilon_n}_{\bs{\zeta}}=-AV\bs{g}^{\epsilon_n}_{\bs{\zeta}}+\overline{A}\,\overline{V}\bs{g}^{\epsilon_n}_{\bs{\zeta}}$ converges weakly to $-A\bs{f}+\overline{A}\bs{h}$, and strongly to $\Gamma_{\bs{\zeta}}$. Hence $\Gamma_{\bs{\zeta}}+A\bs{f}=\overline{A}\bs{h}$ in $B$. Let $\bs{w}_{\bs{f}}$ be the radiating solution with boundary values $\bs{f}$ and $\bs{w}_{\bs{h}}$ the incoming solution with boundary values $\bs{h}$. By unique continuation, $\Gamma(\cdot,\bs{\zeta};\bs{p})+\bs{w}_{\bs{f}}=\bs{w}_{\bs{h}}$ in $(\R^2\setminus\overline{D})\setminus\{\bs{\zeta}\}$. The left-hand side is radiating and the right-hand side is incoming, so both vanish outside a large disk by \cref{lem:rellich}(a), hence everywhere by unique continuation. Thus $\Gamma_{\bs{\zeta}}=A(-\bs{f})\in\mrm{Range}(A)$, which contradicts \cref{lem:rangeA}.
\end{proof}

In practice, $\partial D$ is unknown, so the norm $\Vert V\bs{g}\Vert_{\Hh}$ cannot be computed. Instead, we use $\Vert\bs{g}_{\bs{\zeta}}\Vert_{L^2(B)^2}$ as an indicator, where $\bs{g}_{\bs{\zeta}}$ is a regularized solution to $I\bs{g}_{\bs{\zeta}}=\Gamma_{\bs{\zeta}}$. Since $V$ and $\overline{V}$ are bounded, \cref{thm:lsm-I}(ii) implies that $\Vert\bs{g}^\epsilon_{\bs{\zeta}}\Vert_{L^2(B)^2}\to\infty$ for $\bs{\zeta}\notin D$. As in the classical LSM, however, (i) does not imply that $\Vert\bs{g}^\epsilon_{\bs{\zeta}}\Vert_{L^2(B)^2}$ remains bounded for $\bs{\zeta}\in D$, nor that the regularized solution behaves like $\bs{g}^\epsilon_{\bs{\zeta}}$. For far-field data, the generalized LSM closes these gaps by penalizing a computable quantity equivalent to $\Vert V\bs{g}\Vert_{\Hh}$ \cite{audibert2014,audibert2017}.

\section{Numerical experiments}\label{sec:numerics}

The solution to the inverse elastic scattering problem consists of two steps. First, the cross-correlation matrix \cref{eq:C-matrix} is filled out in the data acquisition step (direct problem). This entails solving \cref{eq:scattering} for $L$ sources $\bs{z}_\ell$ with polarizations $\bs{p}_\ell$, and evaluating both components of the total field at $J$ points $\bs{x}_j$. Second, we probe the medium by solving the system $C\bs{g}_{\bs{\zeta}}=\Gamma_{\bs{\zeta}}$ for several sampling points $\bs{\zeta}\in\R^2$, in the data processing step (inverse problem). The right-hand side $\Gamma_{\bs{\zeta}}\in\C^{2J}$ collects the values $\Gamma(\bs{x}_j,\bs{\zeta})\bs{p}_0$, $1\leq j\leq J$, with the fixed polarization $\bs{p}_0=(1,1)/\sqrt{2}$ (\cref{thm:lsm-I} holds for any polarization, and one suffices). By \cref{thm:lsm-I}, the obstacle $D$ is recovered as the set of sampling points $\bs{\zeta}$ for which $\Vert\bs{g}_{\bs{\zeta}}\Vert_2$ is small. We plot the indicator function $1/\Vert\bs{g}_{\bs{\zeta}}\Vert_2$, normalized to a maximum of $1$.

\paragraph{Parameters} Since $\lambda$ denotes the Lam\'e constant, we write $\lambda_s=2\pi/k_s$ and $\lambda_p=2\pi/k_p$ for the S and P wavelengths. Up to rescaling, the problem only depends on the dimensionless quantities $k_s\rho(D)$, where $\rho(D)$ is the radius of the smallest disk that contains $D$, $c_p/c_s=k_s/k_p$, $R/\lambda_s$, and the geometry of $B$ in units of $\lambda_s$. Unless stated otherwise, we take $\omega=2\pi$, $\mu=1$, and $\lambda=2$, so that $k_s=2\pi$ ($\lambda_s=1$) and $c_p/c_s=2$, i.e., $k_p=\pi$, which corresponds to a Poisson ratio $\nu=1/3$ in plane strain. As in the acoustic case \cite[eq.~(5.5)]{montanelli2023}, we use $J=128$ receivers, equispaced on the circle of radius $5\lambda_s$ centered at the origin,
\begin{align}\label{eq:receivers}
\bs{x}_j = 5\lambda_s\,(\cos\vartheta_j,\sin\vartheta_j), \qquad \vartheta_j = \frac{2\pi}{J}(j-1), \qquad 1\leq j\leq J,
\end{align}
at which both components of the displacement are recorded, and sources on the circle $S_R$ of radius $R=50\lambda_s$. We use the two-family design \cref{eq:two-family} with $L=2048$ sources, i.e., $\pi_pL\approx1365$ sources polarized along $\er$ and $\pi_sL\approx683$ along $\et$, since $\pi_p=k_s/(k_p+k_s)=2/3$. As in \cite[eq.~(5.6)]{montanelli2023}, the $L_f$ sources of each family are located at nearly equispaced points on $S_R$,
\begin{align}\label{eq:jitter}
\bs{z}_\ell = R\,(\cos\theta_\ell,\sin\theta_\ell), \qquad \theta_\ell = \frac{2\pi}{L_f}\left(\ell-1+\beta_\ell\right), \qquad 1\leq\ell\leq L_f,
\end{align}
where $\beta_\ell$ is drawn from the uniform distribution on $[0,\beta]$, with $\beta=0.1$ unless stated otherwise. The default obstacle is the kite $\bs{x}(t)=\bs{c}+0.6\,(\cos t+0.65\cos2t-0.65,\,1.5\sin t)$, for which $k_s\rho(D)\approx2\pi$; its center $\bs{c}$, at distance $2\sqrt{2}\lambda_s$ from the origin, varies between the experiments, so that the obstacle is not centered within the receivers. The sampling points form a $128\times128$ grid on $[-6\lambda_s,6\lambda_s]^2$.

\paragraph{Solving the direct problem} All computations are performed with \textsc{spectra}, an open-source Python package for two-dimensional acoustic and elastic inverse scattering, available at \url{https://github.com/Hadrien-Montanelli/spectra}. To solve the exterior Dirichlet problem \cref{eq:scattering}, we represent the scattered field as a single-layer potential and use a high-order Nystr\"{o}m discretization of the resulting boundary integral equation, in which the logarithmic singularities of the kernels are handled by Kress quadrature \cite[sect.~3.6]{colton2019}, \cite{kress1996,sloan1993}; we use $16$ points per S wavelength on $\partial D$. The solver is validated against the semi-analytical solution for a disk, obtained by Fourier series, and against manufactured solutions on non-circular obstacles. \textsc{spectra} also implements the LSM, which we use for the inverse problem.

\paragraph{Solving the inverse problem} To simulate noisy measurements, we multiply the recorded fields $\bs{u}(\bs{x}_j,\bs{z}_\ell;\bs{p}_\ell)$ by $1+\eta\,\xi$, where $\xi=\xi_1+i\xi_2$ and the $\xi_1,\xi_2$ are independent standard Gaussian variables, before constructing $C$; this yields a noisy matrix $C_\eta$. To solve $C_\eta\bs{g}_{\bs{\zeta}}=\Gamma_{\bs{\zeta}}$, we compute the SVD of $C_\eta$ and apply Tikhonov regularization, with the regularization parameter chosen by Morozov's discrepancy principle, as in \cite[sect.~5]{montanelli2023}, with noise level $\delta=\max(\Vert C_\eta-C\Vert_2,10^{-4}\Vert C_\eta\Vert_2)$.

\begin{figure}
\centering
\includegraphics[width=0.48\textwidth]{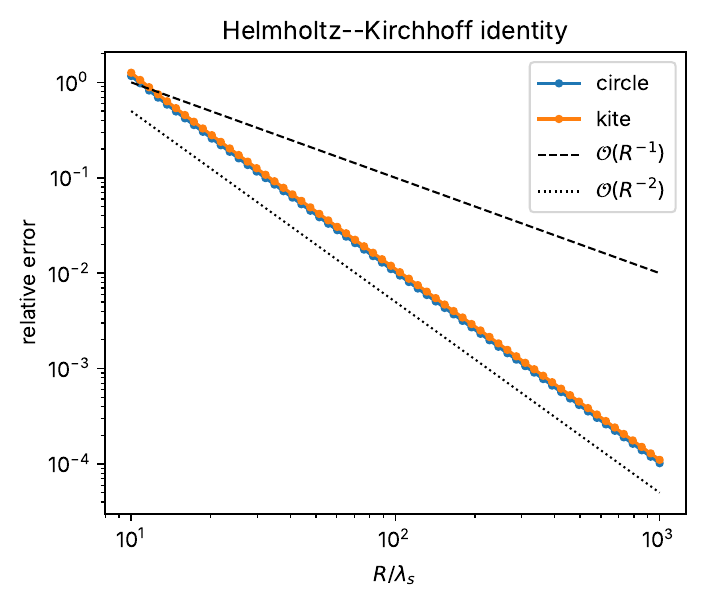}
\hfill
\includegraphics[width=0.48\textwidth]{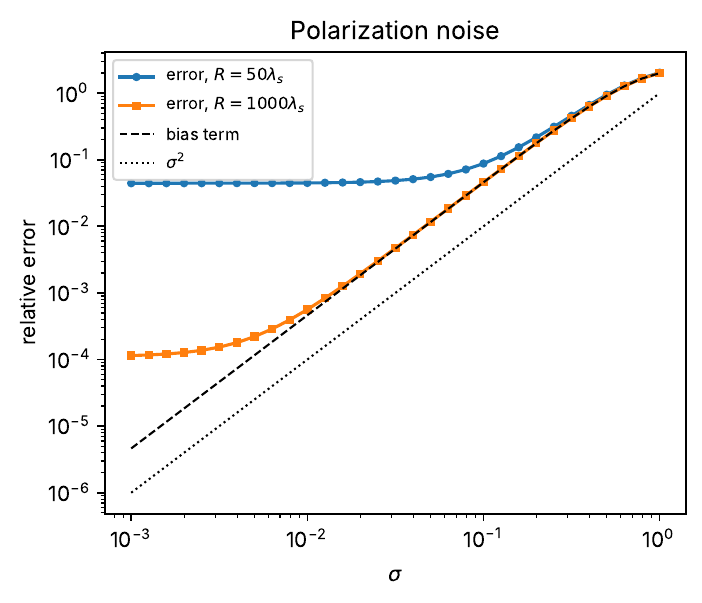}
\caption{Left: relative error in the Helmholtz--Kirchhoff identity \cref{eq:HKU-flux} as a function of $R$, for a disk and a kite. Right: relative error in \cref{eq:HKU-flux} when $C_{\Qeq}$ is replaced by $C_Q/\kappa$, for polarizations rotated by random angles with variance $\sigma^2$, for $R=50\lambda_s$ and $R=1000\lambda_s$, and bias term of \cref{cor:noise} (for $R=1000\lambda_s$).}
\label{fig:hk}
\end{figure}

\paragraph{Helmholtz--Kirchhoff identity} We first verify \cref{thm:HKU}. For a disk of radius $\lambda_s$ and for the kite, both centered at $\bs{c}=(-2\lambda_s,2\lambda_s)$, and for $8$ points $\bs{x},\bs{y}$ on the circle of receivers, we compute the relative error between both sides of \cref{eq:HKU-flux}, with $L=1024$ exactly equispaced sources polarized along $\er$ and $L$ exactly equispaced sources polarized along $\et$, so that the quadrature error does not mask the decay in $R$, for $60$ values of $R$ between $10\lambda_s$ and $1000\lambda_s$. Since the integrand has an angular bandwidth independent of $R$, $L$ can be kept fixed (\cref{rem:quadrature}). The error decays like $\OO(R^{-2})$ for both obstacles, from about $1$ at $R=10\lambda_s$ to $10^{-4}$ at $R=1000\lambda_s$; see \cref{fig:hk} (left). This supports the remark after \cref{thm:HKU} that the $\OO(R^{-1})$ bound is not sharp.

\paragraph{Polarization noise} We then verify \cref{cor:noise}, for the kite centered at $(-2\lambda_s,2\lambda_s)$ and the same $8$ points $\bs{x},\bs{y}$ as above. The polarizations of the two-family design are rotated by random angles $\alpha,\gamma\sim\mathcal{N}(0,\sigma^2)$. A single draw of the angles yields random correlations, but \cref{cor:noise} is deterministic: it involves the polarizations only through their second moment
\begin{align*}
Q = \kappa\Qeq + \kappa b\left(\frac{1}{k_p}-\frac{1}{k_s}\right)\Theta, \qquad b=\frac{1}{2}\big(1-e^{-2\sigma^2}\big),
\end{align*}
and states that $C_Q/\kappa$ satisfies \cref{eq:HKU-flux} up to the bias term in \cref{eq:noise-bias}, which is of size $\OO(b)=\OO(\sigma^2)$. Since $C_Q$ is linear in $Q$, it is a combination of the correlations $C_{\er\er^T}$ and $C_{\et\et^T}$ of the fields generated by radial and tangential forces, which we compute with $L=1024$ equispaced sources; no random draws are needed. We measure the error made by using $C_Q/\kappa$ instead of $C_{\Qeq}$ in \cref{eq:HKU-flux}, i.e., the relative error between $[\Usc-\overline{\Usc}](\bs{x},\bs{y})$ and $-[\Gamma-\overline{\Gamma}](\bs{x},\bs{y})+\frac{2i\omega^2}{\kappa}C_Q(\bs{x},\bs{y})$, for $\sigma$ between $10^{-3}$ and $1$; see \cref{fig:hk} (right). This error is the sum of the bias, which we also plot, and of the error of the identity itself, which does not depend on $\sigma$. For $R=50\lambda_s$, the latter is about $4\times10^{-2}$ and hides the bias for $\sigma\lesssim0.1$. For $R=1000\lambda_s$, it is about $10^{-4}$, and the error follows the bias, which grows like $4.6\,\sigma^2$, from $\sigma\approx10^{-2}$ up to $\sigma=1$.

\begin{figure}
\centering
\includegraphics[width=0.32\textwidth]{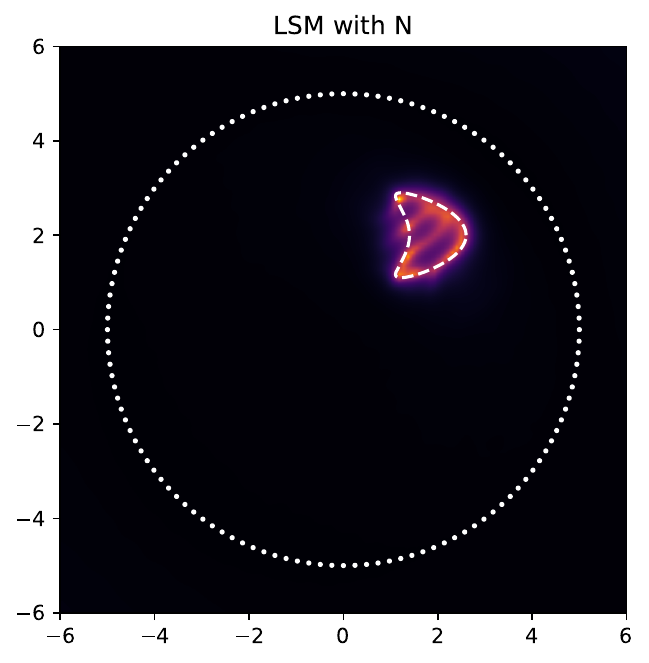}
\includegraphics[width=0.32\textwidth]{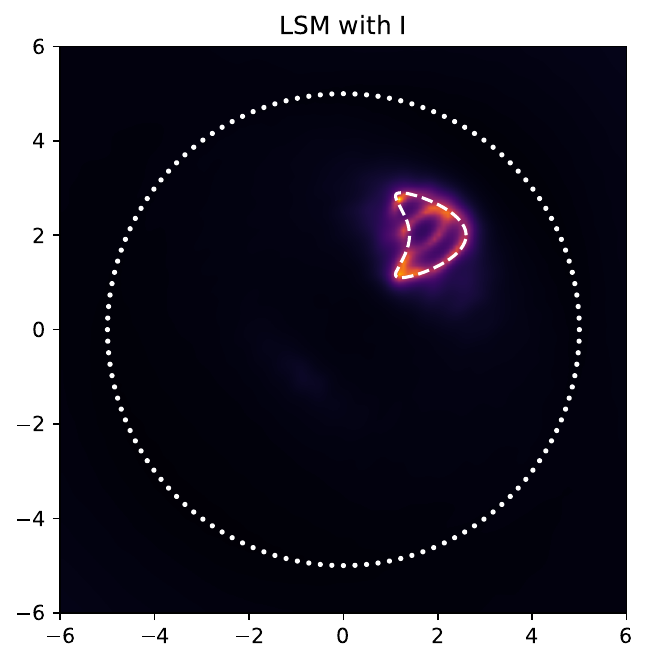}
\includegraphics[width=0.32\textwidth]{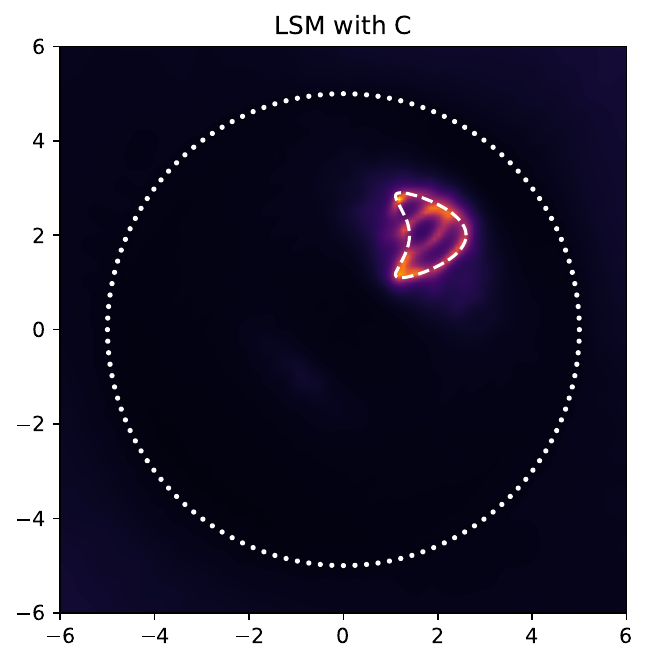}
\caption{LSM reconstructions of a kite with the near-field matrix $N$ (left), the imaginary near-field matrix $I=N-\overline{N}$ (middle), and the cross-correlation matrix $C$ built from equipartitioned sources ($\sigma=0$) (right), with $\eta=1\%$. The dashed line is the true boundary and the dots are the receivers.}
\label{fig:full}
\end{figure}

\paragraph{Full-aperture measurements} We compare the LSM with the near-field matrix $N$, the imaginary near-field matrix $N-\overline{N}$, and the cross-correlation matrix \cref{eq:C-matrix} built from equipartitioned sources, i.e., with unperturbed polarizations ($\sigma=0$), for the kite centered at $(2\lambda_s,2\lambda_s)$, with noise $\eta=1\%$. Without noise, $C$ and $N-\overline{N}$ differ by about $4\%$ in relative norm, which is consistent with the $\OO(R^{-2})$ decay of the error in \cref{eq:HKU-flux}. The three reconstructions recover the boundary of the kite and are nearly identical, which confirms \cref{eq:C-approx}; the reconstruction with $C$ has a slightly higher background level; see \cref{fig:full}. The noise affects $C$ differently from $N-\overline{N}$. The recorded fields are dominated by the incident field, so the noise on the correlations is proportional to the total field, and it remains after the free-space part $2i\operatorname{Im}\Gamma$ is subtracted; it is only reduced by averaging over the sources, like $1/\sqrt{L}$. Hence the noise on $C$ grows with the distance between the receivers and the obstacle: with $L=2048$, $\eta=1\%$ yields a relative error of about $1\%$ in $C$ for receivers on a circle of radius $5\lambda_s$, and of about $2\%$ for receivers on a circle of radius $10\lambda_s$.

\begin{figure}
\centering
\includegraphics[width=0.32\textwidth]{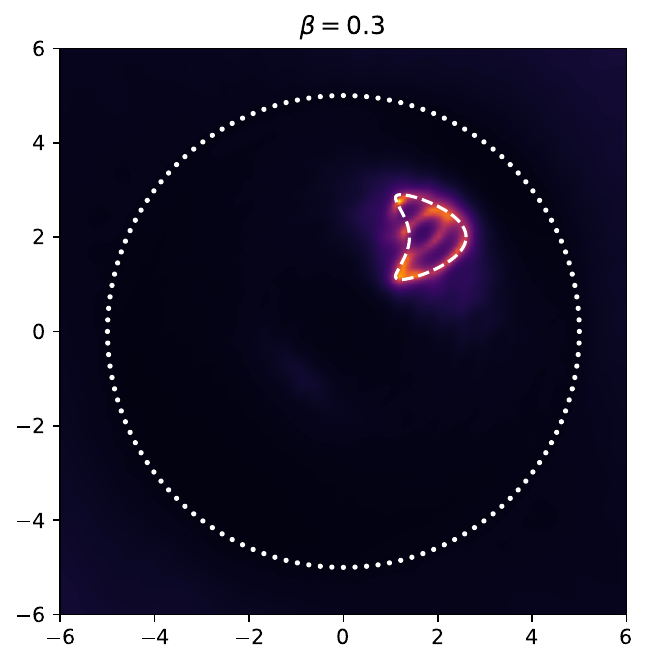}
\includegraphics[width=0.32\textwidth]{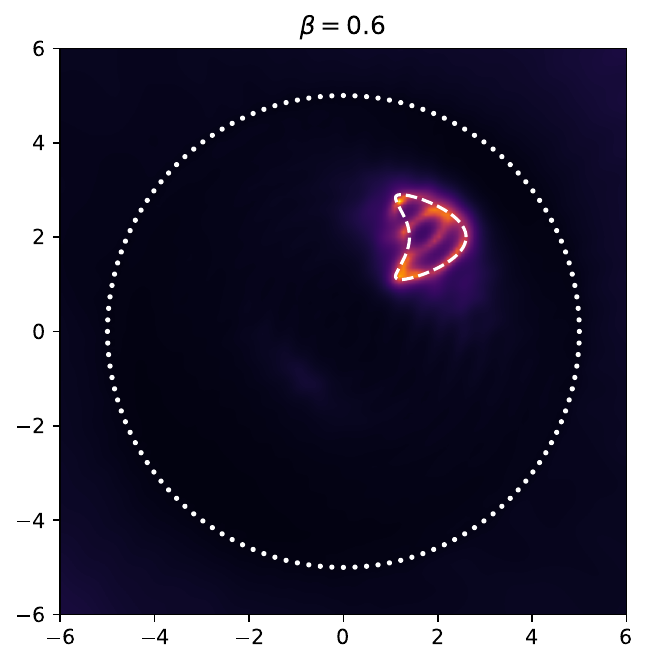}
\includegraphics[width=0.32\textwidth]{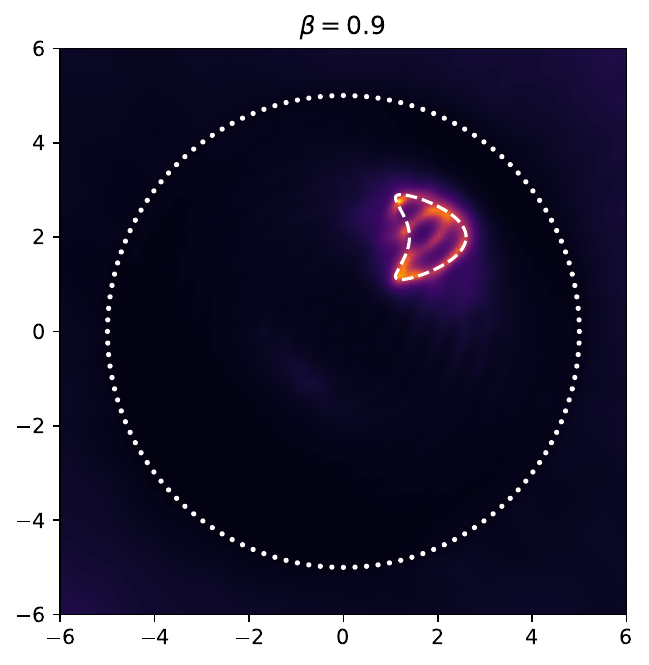}\\[0.5em]
\includegraphics[width=0.32\textwidth]{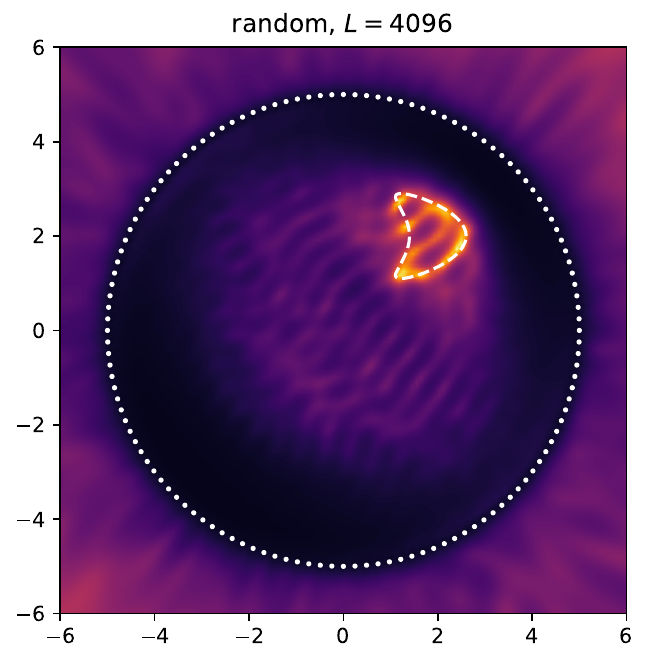}
\includegraphics[width=0.32\textwidth]{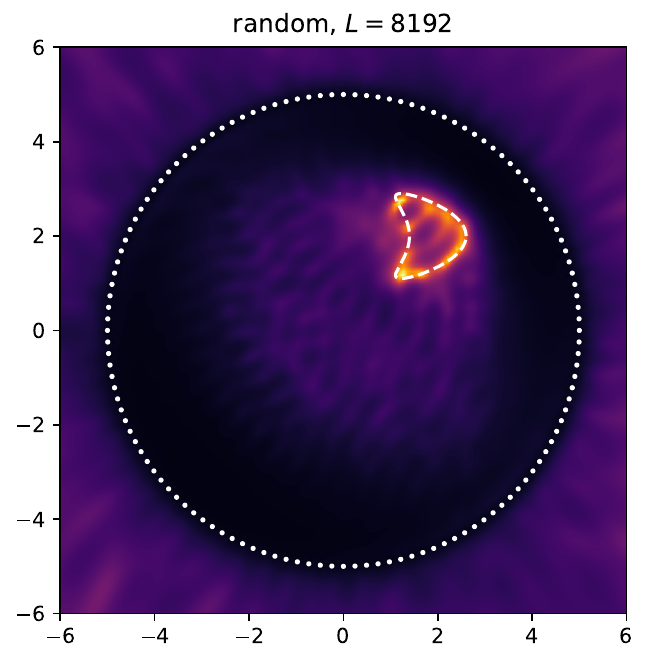}
\includegraphics[width=0.32\textwidth]{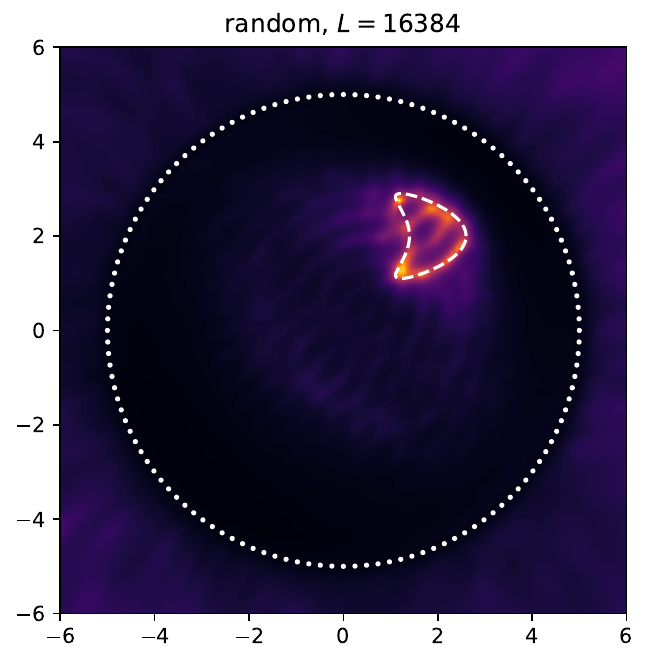}
\caption{LSM reconstructions of a kite with the cross-correlation matrix $C$ built from equipartitioned sources ($\sigma=0$), with $L=2048$ perturbed equispaced positions \cref{eq:jitter} for $\beta\in\{0.3,0.6,0.9\}$ (top), and with $L\in\{4096,8192,16384\}$ independent, uniformly distributed positions (bottom), with $\eta=1\%$.}
\label{fig:random}
\end{figure}

\paragraph{Perturbed and random positions} We repeat the experiment with $C$ for larger perturbations of the positions, i.e., $\beta\in\{0.3,0.6,0.9\}$ in \cref{eq:jitter}, and for fully random sources, as in \cref{sec:finite}: independent positions uniformly distributed on $S_R$, each source being polarized along $\er$ with probability $\pi_p$ and along $\et$ with probability $\pi_s$. Without noise, $C$ and $N-\overline{N}$ differ by about $4\%$, $6\%$, and $8\%$ for $\beta=0.3$, $0.6$, and $0.9$, and the reconstructions are nearly unchanged. For fully random sources, however, they differ by about $66\%$, $49\%$, and $32\%$ for $L=4096$, $8192$, and $16384$, in agreement with the rate $1/\sqrt{L}$ of \cref{prop:sampling}: an extremely large number of random sources, about $10^6$, is needed to match the accuracy of $2048$ perturbed equispaced sources (\cref{rem:quadrature}), since the sampling error, like the measurement noise, is amplified by the free-space part of the correlations; see \cref{fig:random}. In the remaining experiments, we use $\beta=0.1$.

\begin{figure}
\centering
\includegraphics[width=0.32\textwidth]{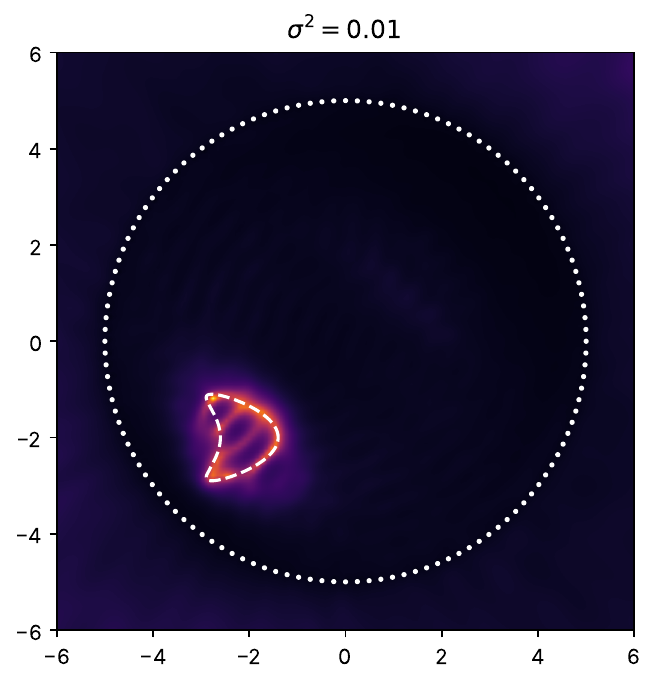}
\includegraphics[width=0.32\textwidth]{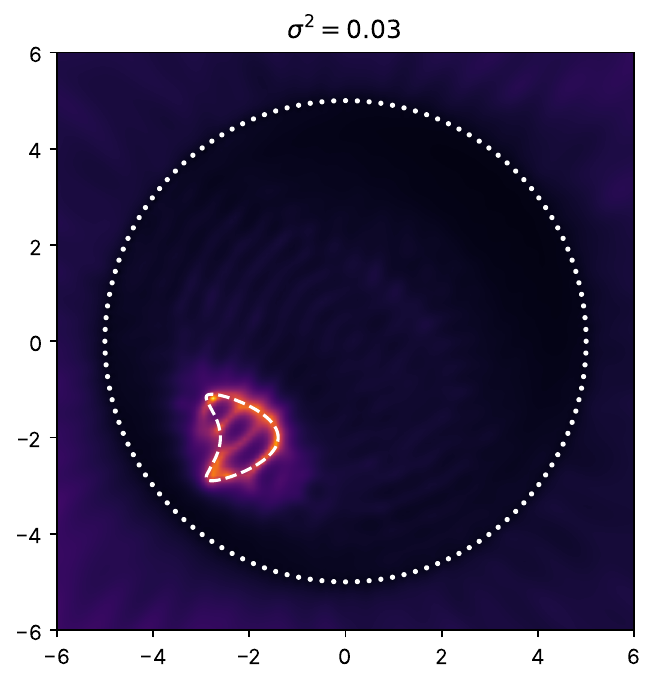}
\includegraphics[width=0.32\textwidth]{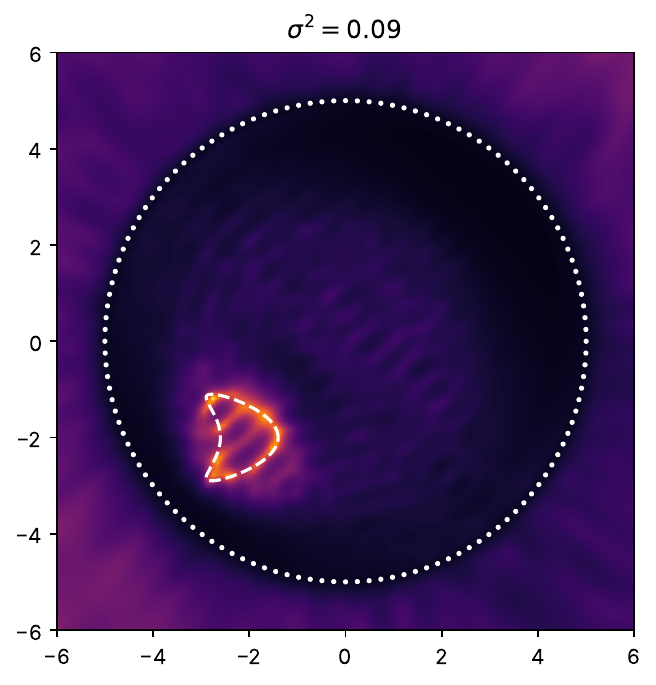}
\caption{LSM reconstructions of a kite with the cross-correlation matrix $C$, for random rotations of the polarizations with variance $\sigma^2\in\{0.01,0.03,0.09\}$ (left to right), with $\eta=1\%$.}
\label{fig:polarizations}
\end{figure}

\paragraph{Influence of the polarizations} We study the influence of random rotations of the polarizations, with $\sigma^2\in\{0.01,0.03,0.09\}$, on the reconstructions with $C$ of the kite centered at $(-2\lambda_s,-2\lambda_s)$, with $\eta=1\%$. The reconstructions degrade gradually as $\sigma^2$ increases, with artifacts mostly near and outside the circle of receivers, and the boundary remains well recovered for $\sigma^2=0.09$, i.e., for rotations of about $17^\circ$; see \cref{fig:polarizations}.

\begin{figure}
\centering
\includegraphics[width=0.32\textwidth]{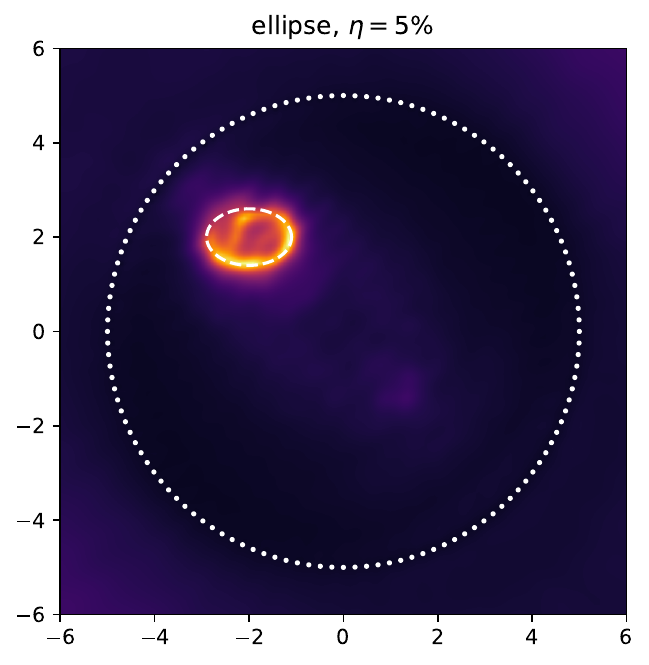}
\includegraphics[width=0.32\textwidth]{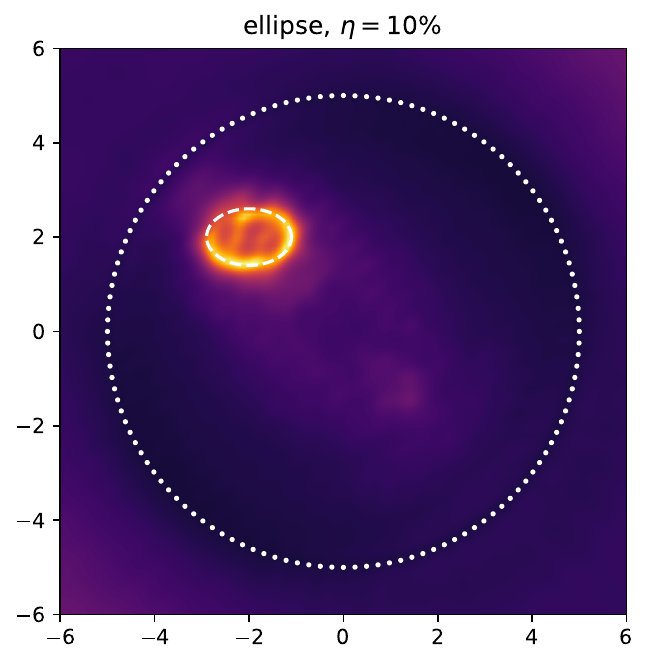}
\includegraphics[width=0.32\textwidth]{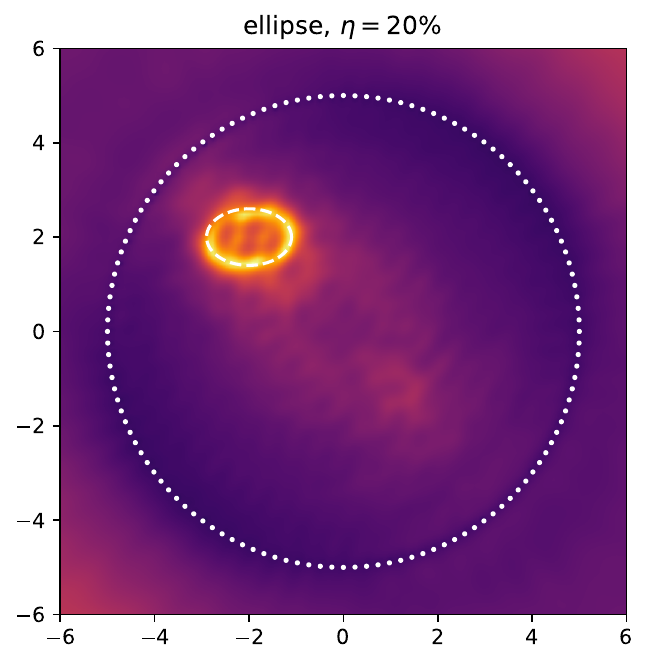}\\[0.5em]
\includegraphics[width=0.32\textwidth]{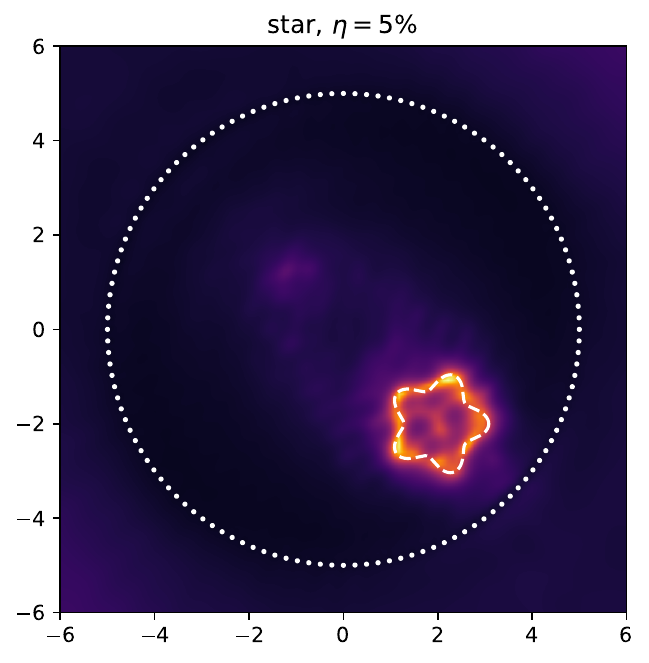}
\includegraphics[width=0.32\textwidth]{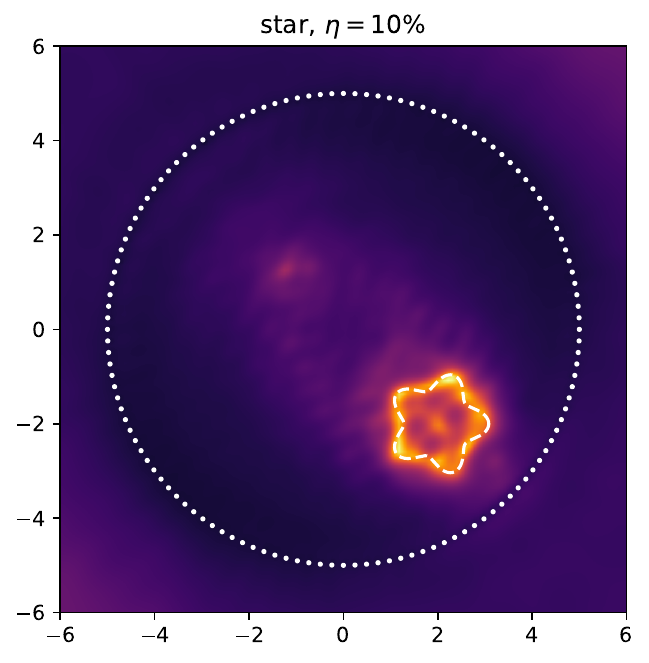}
\includegraphics[width=0.32\textwidth]{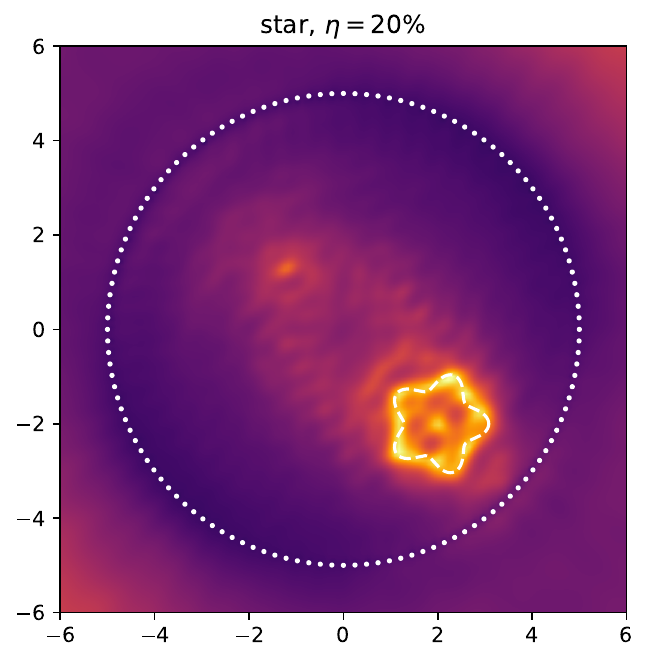}
\caption{LSM reconstructions of an ellipse (top) and a five-pointed star (bottom) with the cross-correlation matrix $C$ built from $L=16384$ equipartitioned sources ($\sigma=0$), for $\eta\in\{5\%,10\%,20\%\}$ (left to right).}
\label{fig:noise}
\end{figure}

\paragraph{Influence of the noise} We study the influence of noise, with $\eta\in\{5\%,10\%,20\%\}$, on the reconstructions with $C$, built from equipartitioned sources ($\sigma=0$), of an ellipse with semi-axes $0.9$ and $0.6$ centered at $(-2\lambda_s,2\lambda_s)$, and of a smooth five-pointed star $r(t)=0.9(1+0.2\cos5t)$ centered at $(2\lambda_s,-2\lambda_s)$. For this experiment, we increase the number of sources to $L=16384$, since the effect of the noise on $C$ decreases like $1/\sqrt{L}$; these noise levels then yield relative errors in $C$ of about $2\%$, $4\%$, and $10\%$ for the star. The boundaries are well recovered in all cases; as $\eta$ increases, the background level rises, mostly outside the circle of receivers; see \cref{fig:noise}.

\begin{figure}
\centering
\includegraphics[width=0.32\textwidth]{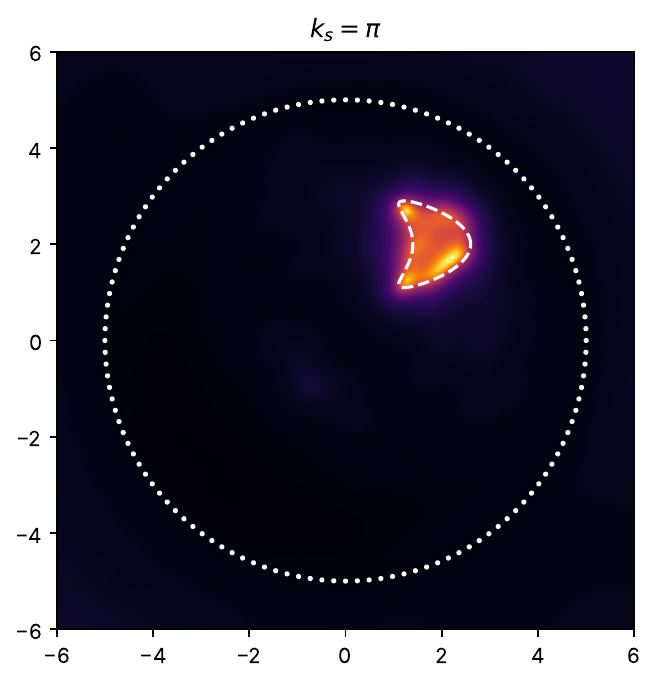}
\includegraphics[width=0.32\textwidth]{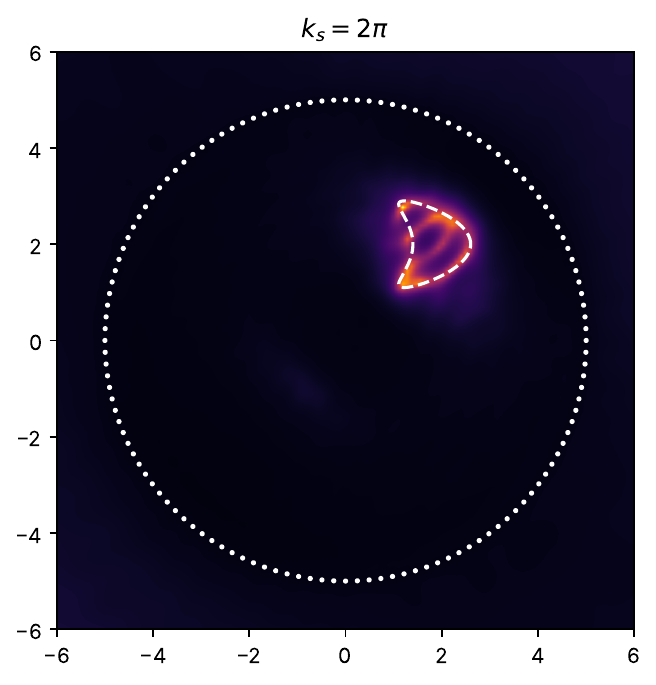}
\includegraphics[width=0.32\textwidth]{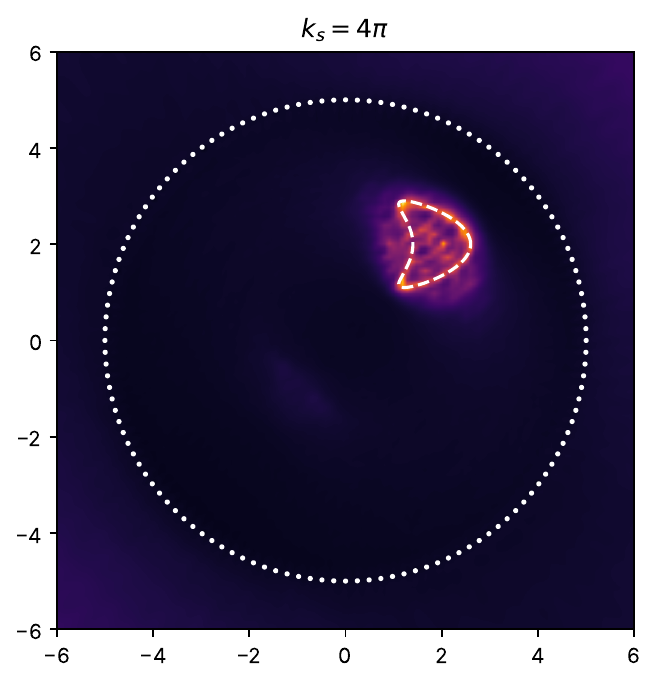}\\[0.5em]
\includegraphics[width=0.32\textwidth]{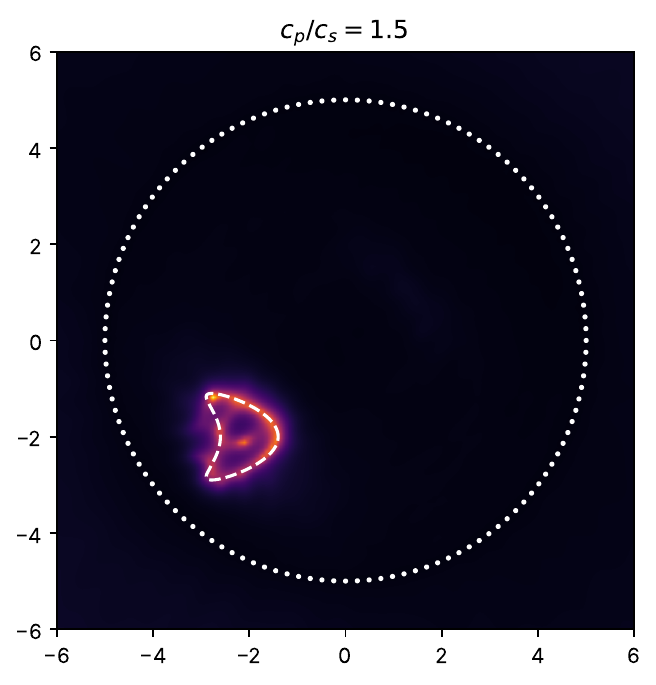}
\includegraphics[width=0.32\textwidth]{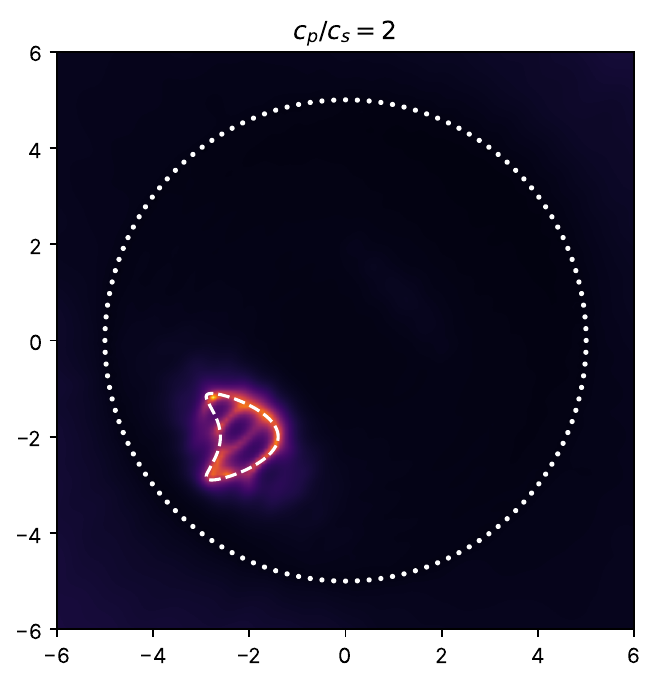}
\includegraphics[width=0.32\textwidth]{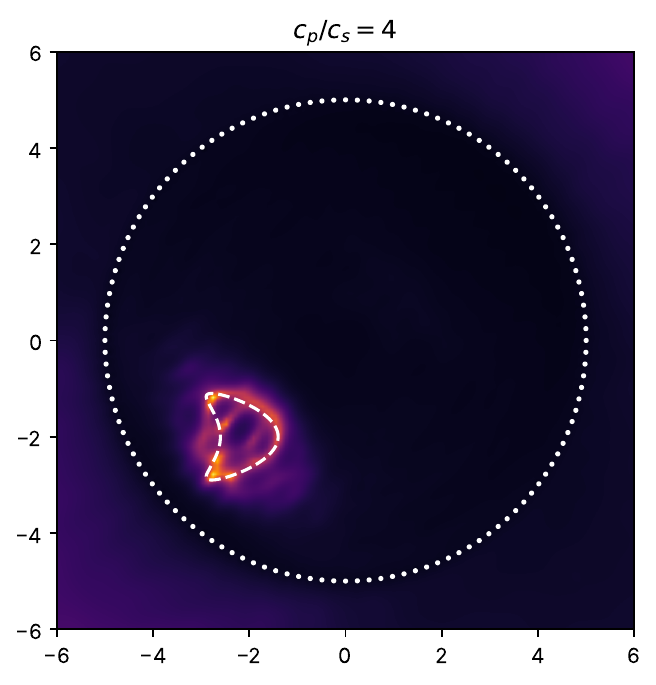}
\caption{LSM reconstructions of a kite with the cross-correlation matrix $C$ built from equipartitioned sources ($\sigma=0$), for $k_s\in\{\pi,2\pi,4\pi\}$ at $c_p/c_s=2$ and fixed geometry (top), and for $c_p/c_s\in\{1.5,2,4\}$ at $k_s=2\pi$ (bottom), with $\eta=1\%$.}
\label{fig:wavenumbers}
\end{figure}

\paragraph{Influence of the wavenumbers} We study the influence of the frequency and of the speed ratio, with equipartitioned sources ($\sigma=0$) and $\eta=1\%$. First, we keep the default geometry, i.e., the kite centered at $(2,2)$, the receivers on the circle of radius $5$, and the sources on the circle of radius $R=50$, and take $k_s\in\{\pi,2\pi,4\pi\}$ at fixed $c_p/c_s=2$, i.e., $k_p=k_s/2$, so that $k_s\rho(D)\approx k_s$. For $k_s=\pi$, the kite is located but its concave part is not resolved; the resolution improves as $k_s$ increases, and the boundary is sharply recovered for $k_s=4\pi$. Second, we take $c_p/c_s\in\{1.5,2,4\}$ at fixed $k_s=2\pi$, for the kite centered at $(-2,-2)$. The kite is recovered for all three speed ratios; see \cref{fig:wavenumbers}.

\begin{figure}
\centering
\includegraphics[width=0.32\textwidth]{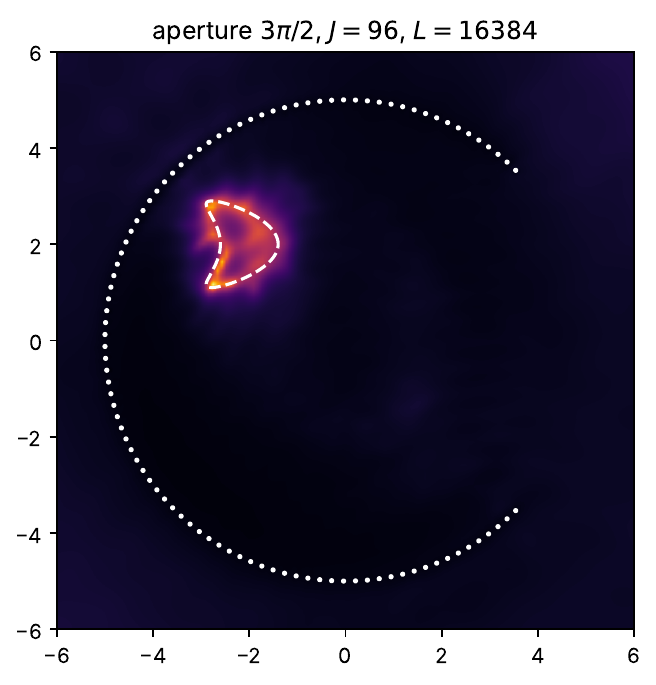}
\includegraphics[width=0.32\textwidth]{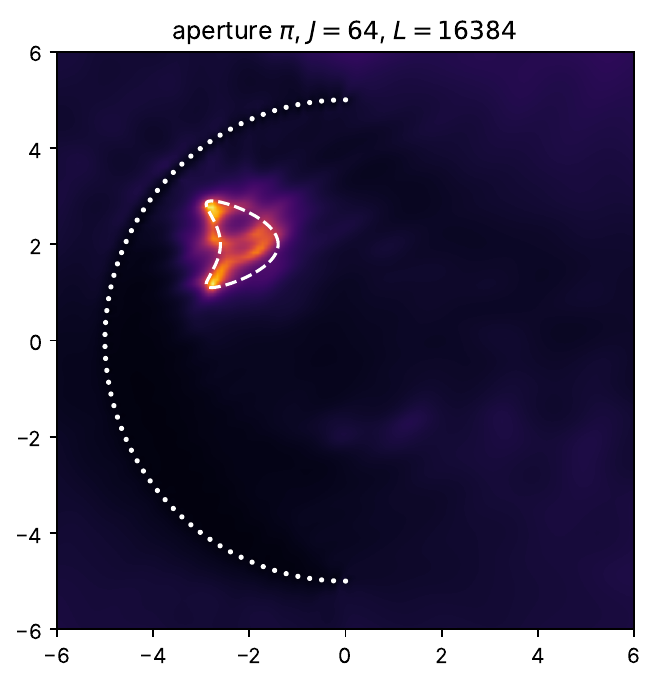}
\includegraphics[width=0.32\textwidth]{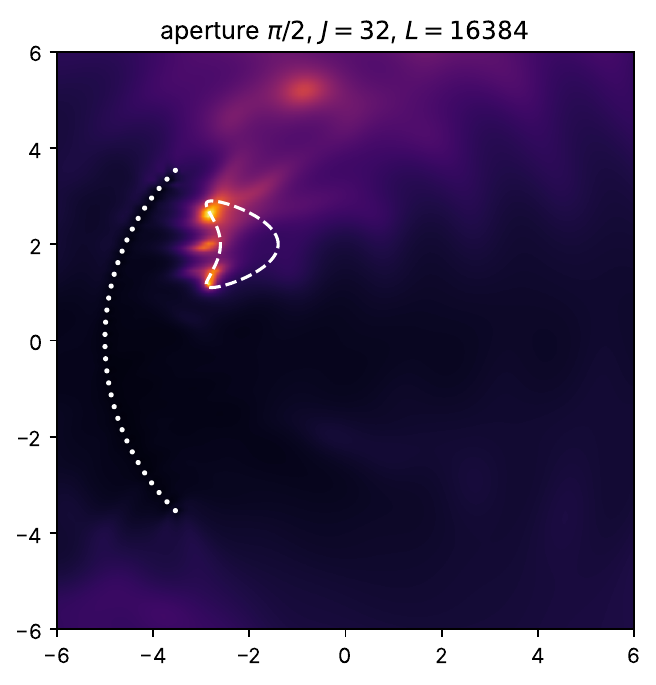}
\caption{LSM reconstructions of a kite with the cross-correlation matrix $C$ built from $L=16384$ equipartitioned sources ($\sigma=0$) on the whole of $S_R$, with receivers on arcs of angle $3\pi/2$ (left), $\pi$ (middle), and $\pi/2$ (right), and $\eta=1\%$.}
\label{fig:aperture}
\end{figure}

\paragraph{Limited-aperture measurements} Finally, we only limit the aperture of the receivers. For the kite centered at $(-2\lambda_s,2\lambda_s)$, we place $96$, $64$, and $32$ receivers on arcs of angle $3\pi/2$, $\pi$, and $\pi/2$ of the circle of radius $5\lambda_s$, centered on the concave side of the kite, i.e., with the same density of receivers as on the full circle, and we use $L=16384$ sources. The sources, by contrast, remain equipartitioned on the whole of $S_R$: if they only covered part of $S_R$, then $Q$ would vanish on the rest of $S_R$, the bias in \cref{thm:HKC} would be of order one, and $C$ would no longer approximate $N-\overline{N}$. In other words, the Helmholtz--Kirchhoff identity requires a full aperture of sources, but not of receivers. As the aperture of the receivers decreases, the part of the boundary that faces them is still recovered, while the rest of the boundary fades and artifacts appear, as for the classical LSM with limited-aperture data \cite{audibert2017}; see \cref{fig:aperture}.

\section{Conclusions}

We have extended the LSM for random sources to the inverse elastic scattering problem in two dimensions. The key difference with the acoustic case is that elastic cross-correlations reproduce the imaginary part of the near-field operator only if the sources are equipartitioned. We have introduced a correlation tensor that can be computed from receiver data alone, and proved a Helmholtz--Kirchhoff identity for cross-correlations with an explicit bias for arbitrary source polarizations. Systematic deviations from equipartition produce a bias of first order, while random polarization errors with zero mean produce a bias of second order only. We have justified the LSM with the imaginary near-field operator.

This study suggests several extensions. The first is to establish the sharp rate $\OO(R^{-2})$ in the Helmholtz--Kirchhoff identities, which we observed numerically. The second is to handle completely random polarizations, e.g., isotropic ones with $Q=\frac{1}{2}I$, for which the bias is of order one. The third is to consider sources whose positions cover only part of $S_R$, which is the typical situation in seismology, where noise sources are concentrated in specific regions; in this case, $Q$ vanishes on part of $S_R$, and the bias is again of order one. The fourth is to replace point forces by data generated by small random scatterers, as in the acoustic case \cite{montanelli2024b}, and, more generally, to consider random media.

\section*{Acknowledgments}

We thank Lorenzo Audibert and Houssem Haddar for discussions on the LSM in elasticity, and Josselin Garnier for his feedback on \cref{sec:HK}.

\bibliographystyle{siamplain}
\bibliography{references_elastic}

\begin{thebibliography}{10}

\bibitem{ammari2013}
{\sc H.~Ammari, E.~Bretin, J.~Garnier, W.~Jing, H.~Kang, and A.~Wahab}, {\em
  Localization, stability, and resolution of topological derivative based
  imaging functionals in elasticity}, SIAM J. Imaging Sci., 6 (2013),
  pp.~2174--2212.

\bibitem{ammari2015}
{\sc H.~Ammari, E.~Bretin, J.~Garnier, H.~Kang, H.~Lee, and A.~Wahab}, {\em
  Mathematical Methods in Elasticity Imaging}, vol.~52 of Princeton Ser. Appl.
  Math., Princeton University Press, Princeton, NJ, 2015.

\bibitem{arens2001}
{\sc T.~Arens}, {\em Linear sampling methods for {2D} inverse elastic wave
  scattering}, Inverse Problems, 17 (2001), pp.~1445--1464.

\bibitem{audibert2014}
{\sc L.~Audibert and H.~Haddar}, {\em A generalized formulation of the linear
  sampling method with exact characterization of targets in terms of farfield
  measurements}, Inverse Problems, 30 (2014), p.~035011.

\bibitem{audibert2017}
{\sc L.~Audibert and H.~Haddar}, {\em The generalized linear sampling method
  for limited aperture measurements}, SIAM J. Imaging Sci., 10 (2017),
  pp.~845--870.

\bibitem{austin2017b}
{\sc A.~P. Austin and L.~N. Trefethen}, {\em Trigonometric interpolation and
  quadrature in perturbed points}, SIAM J. Numer. Anal., 55 (2017),
  pp.~2113--2122.

\bibitem{cakoni2014}
{\sc F.~Cakoni and D.~Colton}, {\em A Qualitative Approach to Inverse
  Scattering Theory}, vol.~188 of Appl. Math. Sci., Springer, New York, 2014.

\bibitem{cakoni2016}
{\sc F.~Cakoni, D.~Colton, and H.~Haddar}, {\em Inverse Scattering Theory and
  Transmission Eigenvalues}, vol.~88 of CBMS-NSF Regional Conf. Ser. in Appl.
  Math., SIAM, Philadelphia, 2016.

\bibitem{campillo2003}
{\sc M.~Campillo and A.~Paul}, {\em Long-range correlations in the diffuse
  seismic coda}, Science, 299 (2003), pp.~547--549.

\bibitem{charalambopoulos2002}
{\sc A.~Charalambopoulos, D.~Gintides, and K.~Kiriaki}, {\em The linear
  sampling method for the transmission problem in three-dimensional linear
  elasticity}, Inverse Problems, 18 (2002), pp.~547--558.

\bibitem{colindeverdiere2011}
{\sc Y.~{Colin de Verdi\`{e}re}}, {\em Scattering and correlations}.
\newblock preprint, arXiv:1103.4450, 2011.

\bibitem{colton2003}
{\sc D.~Colton, H.~Haddar, and M.~Piana}, {\em The linear sampling method in
  inverse electromagnetic scattering theory}, Inverse Problems, 19 (2003),
  pp.~S105--S137.

\bibitem{colton1996}
{\sc D.~Colton and A.~Kirsch}, {\em A simple method for solving inverse
  scattering problems in the resonance region}, Inverse Problems, 12 (1996),
  pp.~383--393.

\bibitem{colton2018}
{\sc D.~Colton and R.~Kress}, {\em Looking back on inverse scattering theory},
  SIAM Rev., 60 (2018), pp.~779--807.

\bibitem{colton2019}
{\sc D.~Colton and R.~Kress}, {\em Inverse Acoustic and Electromagnetic
  Scattering Theory}, vol.~93 of Appl. Math. Sci., Springer, Cham, 4th~ed.,
  2019.

\bibitem{colton1997}
{\sc D.~Colton, M.~Piana, and R.~Potthast}, {\em A simple method using
  {M}orozov's discrepancy principle for solving inverse scattering problems},
  Inverse Problems, 13 (1997), pp.~1477--1493.

\bibitem{draganov2006}
{\sc D.~Draganov, K.~Wapenaar, and J.~Thorbecke}, {\em Seismic interferometry:
  Reconstructing the {E}arth's reflection response}, Geophysics, 71 (2006),
  pp.~SI61--SI70.

\bibitem{montanelli2023}
{\sc J.~Garnier, H.~Haddar, and H.~Montanelli}, {\em The linear sampling method
  for random sources}, SIAM J. Imaging Sci., 16 (2023), pp.~1572--1593.

\bibitem{montanelli2024b}
{\sc J.~Garnier, H.~Haddar, and H.~Montanelli}, {\em The linear sampling method
  for data generated by small random scatterers}, SIAM J. Imaging Sci., 17
  (2024), pp.~2142--2173.

\bibitem{garnier2016}
{\sc J.~Garnier and G.~Papanicolaou}, {\em Passive Imaging with Ambient Noise},
  Cambridge University Press, Cambridge, 2016.

\bibitem{gouedard2008}
{\sc P.~Gou\'{e}dard, L.~Stehly, F.~Brenguier, M.~Campillo, Y.~{Colin de
  Verdi\`{e}re}, E.~Larose, L.~Margerin, P.~Roux, F.~J. S\'{a}nchez-Sesma,
  N.~M. Shapiro, and R.~L. Weaver}, {\em Cross-correlation of random fields:
  Mathematical approach and applications}, Geophys. Prospect., 56 (2008),
  pp.~375--393.

\bibitem{hennino2001}
{\sc R.~Hennino, N.~Tr\'{e}gour\`{e}s, N.~M. Shapiro, L.~Margerin, M.~Campillo,
  B.~A. van Tiggelen, and R.~L. Weaver}, {\em Observation of equipartition of
  seismic waves}, Phys. Rev. Lett., 86 (2001), pp.~3447--3450.

\bibitem{kress1996}
{\sc R.~Kress}, {\em Inverse elastic scattering from a crack}, Inverse
  Problems, 12 (1996), pp.~667--684.

\bibitem{kupradze1979}
{\sc V.~D. Kupradze, T.~G. Gegelia, M.~O. Basheleishvili, and T.~V.
  Burchuladze}, {\em Three-Dimensional Problems of the Mathematical Theory of
  Elasticity and Thermoelasticity}, vol.~25 of North-Holland Ser. Appl. Math.
  Mech., North-Holland, Amsterdam, 1979.

\bibitem{mclean2000}
{\sc W.~McLean}, {\em Strongly Elliptic Systems and Boundary Integral
  Equations}, Cambridge University Press, Cambridge, 2000.

\bibitem{nintcheufata2004}
{\sc S.~{Nintcheu Fata} and B.~B. Guzina}, {\em A linear sampling method for
  near-field inverse problems in elastodynamics}, Inverse Problems, 20 (2004),
  pp.~713--736.

\bibitem{pourahmadian2017}
{\sc F.~Pourahmadian, B.~B. Guzina, and H.~Haddar}, {\em Generalized linear
  sampling method for elastic-wave sensing of heterogeneous fractures}, Inverse
  Problems, 33 (2017), p.~055007.

\bibitem{sanchezsesma2006}
{\sc F.~J. S\'{a}nchez-Sesma and M.~Campillo}, {\em Retrieval of the {G}reen's
  function from cross correlation: The canonical elastic problem}, Bull.
  Seismol. Soc. Amer., 96 (2006), pp.~1182--1191.

\bibitem{shapiro2005}
{\sc N.~M. Shapiro, M.~Campillo, L.~Stehly, and M.~H. Ritzwoller}, {\em
  High-resolution surface-wave tomography from ambient seismic noise}, Science,
  307 (2005), pp.~1615--1618.

\bibitem{sloan1993}
{\sc I.~H. Sloan and R.~Kress}, {\em On the numerical solution of a logarithmic
  integral equation of the first kind for the {H}elmholtz equation}, Numer.
  Math., 66 (1993), pp.~199--214.

\bibitem{trefethen2014}
{\sc L.~N. Trefethen and J.~A.~C. Weideman}, {\em The exponentially convergent
  trapezoidal rule}, SIAM Rev., 56 (2014), pp.~385--458.

\bibitem{wapenaar2004}
{\sc K.~Wapenaar}, {\em Retrieving the elastodynamic {G}reen's function of an
  arbitrary inhomogeneous medium by cross correlation}, Phys. Rev. Lett., 93
  (2004), p.~254301.

\bibitem{wapenaar2006}
{\sc K.~Wapenaar and J.~Fokkema}, {\em Green's function representations for
  seismic interferometry}, Geophysics, 71 (2006), pp.~SI33--SI46.

\bibitem{weaver1982}
{\sc R.~L. Weaver}, {\em On diffuse waves in solid media}, J. Acoust. Soc.
  Amer., 71 (1982), pp.~1608--1609.

\bibitem{weaver2001}
{\sc R.~L. Weaver and O.~I. Lobkis}, {\em Ultrasonics without a source: Thermal
  fluctuation correlations at {MH}z frequencies}, Phys. Rev. Lett., 87 (2001),
  p.~134301.

\end{thebibliography}

\end{document}